\documentclass[11pt,a4paper]{article}
\usepackage[T1]{fontenc}
\usepackage{lmodern,amsmath,amssymb,amsthm,mathtools}
\usepackage[margin=29mm]{geometry}
\usepackage{xcolor,microtype,enumitem}

\newif\ifmarkrevisions
\markrevisionsfalse
\definecolor{revisionred}{RGB}{180,0,0}

\newcommand{\revtext}[1]{{\ifmarkrevisions\color{revisionred}\fi#1}}
\usepackage{tikz,placeins,needspace,caption,graphicx}
\usetikzlibrary{arrows.meta}
\usepackage[hidelinks,hyperfootnotes=false]{hyperref}
\numberwithin{equation}{section}
\newtheorem{theorem}{Theorem}[section]
\newtheorem{lemma}[theorem]{Lemma}
\newtheorem{corollary}[theorem]{Corollary}

\newtheorem{definition}{Definition}[section]
\theoremstyle{remark}
\newtheorem{remark}[theorem]{Remark}

\newtheoremstyle{citedresult}
  {0.65\baselineskip}{0.65\baselineskip}{\itshape}{}{\bfseries}{.}{0.55em}{}
\theoremstyle{citedresult}
\newtheorem*{bgtheorem}{Theorem A}
\newtheorem*{bgquestion}{Open Question~5}
\theoremstyle{remark}

\newcommand{\R}{\mathbb{R}}
\newcommand{\Om}{\Omega}
\newcommand{\eps}{\varepsilon}
\newcommand{\norm}[1]{\left\lVert #1 \right\rVert}
\newcommand{\dist}{\operatorname{dist}}
\newcommand{\supp}{\operatorname{supp}}

\title{\textbf{Uniqueness and Nondegeneracy for Semilinear Dirichlet Problems with Small Drift}}
\author{Meiqi Liu\textsuperscript{*}\qquad Wenming Zou\textsuperscript{\ensuremath{\ddagger}}\\[0.6em]
{\small \textsuperscript{*}School of Mathematical Sciences, Hangzhou Dianzi University, Hangzhou 310018, China}\\
{\small \textsuperscript{\ensuremath{\ddagger}}Department of Mathematical Sciences, Tsinghua University, Beijing 100084, China}}
\date{}

\hypersetup{
  pdfauthor={Meiqi Liu and Wenming Zou},
  pdftitle={Uniqueness and Nondegeneracy for Semilinear Dirichlet Problems with Small Drift}
}

\begin{document}
\maketitle

\begingroup
\renewcommand{\thefootnote}{}
\footnotetext{\par
\textbf{Email addresses.}
\href{mailto:liumq@hdu.edu.cn}{liumq@hdu.edu.cn}~(M.~Liu),
\href{mailto:zou-wm@math.tsinghua.edu.cn}{zou-wm@math.tsinghua.edu.cn}~(W.~Zou)}
\endgroup

\begin{abstract}
We first prove strict stability of the positive bounded solution at zero drift on uniformly $C^{2,\gamma}$ asymptotically uniformly-Lipschitz (AUL) epigraphs for a positive reaction $f$, giving a positive answer to the question left open by Berestycki and Graham (ARMA, 2026, \S\,4.5).
We then prove that, for sufficiently small $\norm{q}_{L^\infty}$, the Dirichlet problem
\[
\begin{cases}
-\Delta u+q(x)\cdot\nabla u=f(u) & \text{in }\Omega,\\
u=0 & \text{on }\partial\Omega,
\end{cases}
\]
admits a unique nondegenerate positive bounded solution on uniformly $C^{2,\gamma}$ domains of three types: AUL epigraphs, exterior domains of compact star-shaped obstacles, and sufficiently large dilations of a fixed domain. This gives a positive answer to the small-drift question of Berestycki and Graham (ARMA, 2026, Open Question~5).
No divergence-free or boundary tangency condition is imposed on $q$. We also establish uniform a priori estimates for the linearized equations and uniform coercivity of the associated Dirichlet forms.
\end{abstract}

\section{Introduction and Main Results}

We study positive bounded steady states of reaction--diffusion equations with drift\revtext{:}
\begin{equation}\label{eq:main}
\begin{cases}
-\Delta u+q(x)\cdot\nabla u=f(u) & \text{in }\Omega,\\
u=0 & \text{on }\partial\Omega\revtext{,}
\end{cases}
\end{equation}
\revtext{where $\Omega\subseteq\R^d$ is a nonempty connected uniformly $C^{2,\gamma}$ domain, not necessarily bounded, with $d\ge2$ and $0<\gamma<1$ (see Section~\ref{sec:uniform-estimates}).} \revtext{The solutions under consideration belong to} $C^2(\Omega)\cap C(\overline\Omega)\cap L^\infty(\Omega)$. \revtext{Our aim is to establish strict stability at zero drift and to show that uniqueness and nondegeneracy persist under small drift.}

\revtext{The reaction $f$ satisfies}
\begin{equation}\label{eq:f}
\begin{gathered}
 f\in C_{\mathrm{loc}}^{1,\gamma}([0,\infty)),\qquad f(0)=f(1)=0,
 \qquad f(s)<0\ (s>1),\qquad f'(1)<0,\\
 f(s)>0\quad(0<s<1),\qquad f'(0)>0 .
\end{gathered}
\end{equation}
Following Berestycki and Graham~\cite{BG}, we call such an $f$ a \emph{positive reaction}. The maximum principle implies that every positive bounded solution of~\eqref{eq:main} takes values in $(0,1]$ (Lemma~\ref{lem:ball-subsolution}). We may therefore modify $f$ for $s>1$ to apply~\cite{BG,JW} without changing the solutions or their linearizations (see Section~\ref{sec:reaction-reduction}).

For $q=0$, uniqueness and symmetry on structured domains have been studied in~\cite{GNN79,BN91,BCN96,BCN97,BG22}; see~\cite{BGW} for stability results for unbalanced bistable reactions. Brezis and Oswald~\cite{BO} proved that smooth bounded domains admit at most one positive solution when $f(s)/s$ is strictly decreasing. For strong-KPP reactions, Berestycki and Graham~\cite{BGKPP} obtained uniqueness when $f'(0)$ lies outside the closure of the principal limit spectrum; see~\cite{BNV94,BR15,BR06} for generalized principal eigenvalues. If $q=\nabla V$ with $V\in L^\infty(\Omega)$, the equation takes the divergence form $-\operatorname{div}(e^{-V}\nabla u)=e^{-V}f(u)$, to which the uniqueness results of Rossi and Tough~\cite{RT} apply under their sublinearity and dimension assumptions. Here we assume neither that $f(s)/s$ is decreasing nor that $q$ is a gradient.

For general positive reactions, Berestycki and Graham~\cite[Theorems~1.1--1.3]{BG} established uniqueness at zero drift on several classes of domains. A domain $\Omega$ is \emph{strongly exterior-star} if $\Omega^c=\R^d\setminus\Omega$ is star-shaped about a nonempty open set of points. Given $\phi\in C^{2,\gamma}_{\mathrm{loc}}(\R^{d-1})$, its epigraph is the open set
\begin{equation}\label{eq:epigraph}
\Omega=\{(x',y)\in\R^{d-1}\times\R:y>\phi(x')\},
\end{equation}
where $x'=(x_1,\ldots,x_{d-1})$ and $y=x_d$. Following~\cite[Definition~1.2]{BG}, we say that such an epigraph is \emph{asymptotically flat} if, for all $1\le i,j\le d-1$,
\[
\partial_i\!\left(\frac{\partial_j\phi}{\sqrt{1+|\nabla\phi|^2}}\right)(x')
\longrightarrow0\qquad\text{as }|x'|\longrightarrow\infty.
\]

\begin{bgtheorem}
\textbf{\textup{(Berestycki and Graham, ARMA, 2026)}}
Assume~\eqref{eq:f} and let $q=0$. Uniqueness is understood among positive bounded solutions.
\begin{enumerate}[label=(\roman*),leftmargin=2em,topsep=0.35em,itemsep=0.15em,parsep=0pt]
\item Suppose $\Omega$ is strongly exterior-star and $\Omega^c$ is compact. Then~\eqref{eq:main} has a unique positive bounded solution.
\item Fix a positive reaction $f$ and a domain $\Omega$. There exists $\underline\kappa(f,\Omega)>0$ such that for all $\kappa\ge\underline\kappa$,~\eqref{eq:main} has a unique bounded positive solution on the dilated domain $\kappa\Omega$.
\item If $\Omega$ is an asymptotically flat epigraph, then~\eqref{eq:main} admits a unique positive bounded solution $u$.
\end{enumerate}
\end{bgtheorem}

\noindent Theorem~A(iii) is a special case of a more general result on epigraphs. We consider local limits of $\Omega-x_n$ along sequences $x_n\in\Omega$ with $|x_n|\to\infty$ (see~\cite[Definition~A.2]{BGKPP} and Section~\ref{sec:compactness}).

\begin{definition}\label{def:aul-epigraph}
An epigraph $\Omega$ of the form~\eqref{eq:epigraph} is
\emph{asymptotically uniformly-Lipschitz} (AUL) if there exists $M>0$
such that every nonempty local limit of $\Omega$ at infinity is either
$\R^d$ or isometric to an epigraph with global Lipschitz constant
at most $M$~\cite[Definition~4.1]{BG}.
\end{definition}

Uniformly Lipschitz and asymptotically flat epigraphs are AUL. The uniqueness result on uniformly Lipschitz epigraphs of Berestycki, Caffarelli, and Nirenberg~\cite{BCN} was extended to AUL epigraphs by Berestycki and Graham~\cite{BG}. Berestycki and Graham also proved strict stability on uniformly Lipschitz epigraphs and stability at infinity on AUL epigraphs. In Section~4.5 of~\cite{BG}, they left open the question of strict stability on AUL epigraphs. Our first result settles this question.

\begin{theorem}\label{ep:strict-stability}
Let $\Omega$ be a fixed uniformly $C^{2,\gamma}$ AUL epigraph, and
suppose that $f$ satisfies~\eqref{eq:f}. Let $u_0$ denote the unique
positive bounded solution of~\eqref{eq:main} for $q=0$ given
by~\cite[Theorem~4.2]{BG}. Set
\[
  L_0=-\Delta-f'(u_0),\qquad
\mathcal E[v]=\int_\Omega\bigl(|\nabla v|^2-f'(u_0)v^2\bigr)\,dx,\quad v\in H_0^1(\Omega).
\]
Then there exists $\mu_\Omega=\mu(f,\Omega)>0$ such that
\begin{equation}\label{ep:global-gap}
  \mathcal E[v]\ge\mu_\Omega\norm{v}_{L^2(\Omega)}^2
  \qquad\text{for every }v\in H_0^1(\Omega).
\end{equation}
In particular, if $h\in C^2(\Omega)\cap C(\overline\Omega)\cap L^\infty(\Omega)$ satisfies
\[
  L_0h=0\quad\text{in }\Omega,\qquad
  h=0\quad\text{on }\partial\Omega,
\]
then $h\equiv0$.
\end{theorem}

We next turn to the problem with drift. As noted in~\cite{BG}, a constant drift can destroy uniqueness in $\R^d$: both a stationary planar front and the state $1$ can solve~\eqref{eq:main}. On the other hand, Berestycki, Hamel, and Rossi~\cite[Theorem~3.7]{BHR} showed that $u\equiv1$ is the only positive bounded solution in $\R^d$ if $\norm{q}_{L^\infty(\R^d)}<2\sqrt{f'(0)}$. This motivates the following question of Berestycki and Graham.

\begin{bgquestion}
\textbf{\textup{(Berestycki and Graham, ARMA, 2026, Section~8.3)}}
Given a vector-field $q:\Omega\to\R^d$, suppose we replace $-\Delta$ by
$-\Delta+q\cdot\nabla$ in~\eqref{eq:main}. Do variations on Theorem~A(i)--(iii) hold? Are additional conditions like $\nabla\cdot q=0$ (divergence-free), $(q\cdot\nu)|_{\partial\Omega}=0$ (non-penetrating), or $|q|\ll1$ (small) helpful?
\end{bgquestion}

For a domain $D$ and $0<\alpha<1$, we write
\[
\mathcal D_\alpha(D)
=C^{0,\alpha}_{\mathrm{loc}}(\overline D;\R^d)\cap L^\infty(D;\R^d),
\qquad \mathcal D_\alpha=\mathcal D_\alpha(\Omega).
\]
We take $q\in\mathcal D_\alpha$ for some $\alpha\in(0,1)$. Write $\norm{\cdot}_\infty$ for the $L^\infty$
norm on the domain under consideration.
When a domain is denoted by $D$, problem~\eqref{eq:main} on $D$ means the same equation and boundary condition with $\Omega$ replaced by $D$.
A positive bounded solution $u$ of~\eqref{eq:main} on $D$ is called \emph{nondegenerate} if the only bounded classical solution of
\[
 (-\Delta+q\cdot\nabla-f'(u))h=0\quad\text{in }D,
 \qquad h=0\quad\text{on }\partial D,
\]
is $h\equiv0$. Here a bounded classical solution means $h\in C^2(D)\cap C(\overline D)\cap L^\infty(D)$.

We give a positive answer for small drift in all three settings of Theorem~A; neither a divergence-free nor a boundary tangency condition is needed. We begin with epigraphs. For $q=0$, Ji and Wang~\cite[Theorem~1.1]{JiEpigraphs} proved uniqueness on every uniformly $C^{2,\gamma}$ epigraph in the plane, but exhibited nonuniqueness in dimensions $d\ge3$. On AUL epigraphs, both uniqueness and nondegeneracy persist under small drift.

\begin{theorem}\label{thm:epigraph}
Let $\Omega$ be a fixed uniformly $C^{2,\gamma}$ AUL epigraph, and
suppose that $f$ satisfies~\eqref{eq:f}. There exists
$\eps=\eps(f,\Omega)>0$ such that, for every $\alpha\in(0,1)$ and every
$q\in\mathcal D_\alpha(\Omega)$ with $\norm{q}_\infty<\eps$,
problem~\eqref{eq:main} has a unique positive bounded solution $u$.
This solution is nondegenerate.
\end{theorem}

\begin{corollary}\label{cor:flat}
The conclusion of Theorem~\ref{thm:epigraph} holds for every fixed
uniformly $C^{2,\gamma}$ asymptotically flat epigraph.
\end{corollary}

We next consider exterior domains. Theorem~A(i) requires an open set of star centers. At zero drift, Ji and Wu~\cite[Theorems~1.1 and~1.2]{JW} showed that a single star center suffices for uniqueness and nondegeneracy. We extend these conclusions to small drift.

\begin{theorem}\label{thm:main}
Let $\Om=\R^d\setminus K$ be a connected uniformly $C^{2,\gamma}$ domain,
where $K$ is compact and star-shaped about some $x_*\in K$, that is,
$x_*+t(y-x_*)\in K$ for every $y\in K$ and $t\in[0,1]$.
Suppose that $f$ satisfies \eqref{eq:f}. There exists
$\eps=\eps(f,\Om)>0$ such that, for every $\alpha\in(0,1)$ and every
$q\in\mathcal D_\alpha$ with $\norm{q}_\infty<\eps$, problem \eqref{eq:main}
has a unique positive bounded solution $u_q$.
\end{theorem}

\begin{corollary}\label{cor:nondeg}
After decreasing $\eps$ if necessary, the solution $u_q$ in
Theorem~\ref{thm:main} is nondegenerate.
\end{corollary}

\begin{remark}
In Theorems~\ref{thm:epigraph}, \ref{thm:main}, and~\ref{thm:dilations}, the drift bound $\eps$ is
independent of $\alpha$ and of the local H\"older seminorms of $q$.
\end{remark}

Even for $q=0$, uniqueness can depend on the scale of the domain.
For certain positive reactions, Ji and Shuai~\cite[Theorem~1.1 and Corollary~1.2]{JiShuai} constructed two
disjoint balls of equal radius whose exterior admits multiple positive
bounded solutions. By Theorem~A(ii), uniqueness holds after sufficiently
large dilations of this configuration.
For the zero-drift problem, Sun and Zhang~\cite[Theorem~1.1]{SZ}
obtained a dilation threshold uniform in the Robin parameter, including
the Dirichlet and Neumann endpoints. Here we obtain a drift bound uniform for all sufficiently large dilations.

\begin{theorem}\label{thm:dilations}
Let $\Omega\subseteq\R^d$ be a fixed nonempty connected uniformly
$C^{2,\gamma}$ domain, and suppose that $f$ satisfies~\eqref{eq:f}.
There exist $\kappa_0\ge1$ and $\eps>0$, depending only on $f$ and
$\Omega$, with the following property. Fix $\kappa\ge\kappa_0$ and
$\alpha\in(0,1)$. If $q\in\mathcal D_\alpha(\kappa\Omega)$ and
$\norm{q}_\infty<\eps$, then~\eqref{eq:main} on $\kappa\Omega$ has a
unique positive bounded solution $u$. This solution is nondegenerate.
\end{theorem}

In these three settings, we now establish a uniform a priori estimate and show that the positive zero-drift spectral gaps persist as uniform coercivity of the linearized forms for small drift.
In the next three results, $D$ is a fixed AUL epigraph as in Theorem~\ref{thm:epigraph}, a fixed exterior domain as in Theorem~\ref{thm:main}, or a dilation $\kappa\Omega$ as in Theorem~\ref{thm:dilations}. All constants may depend on $f$ and the fixed domain (the reference domain for dilations), but are independent of the H\"older exponents and local H\"older seminorms of the drifts. In the dilation case they are uniform for $\kappa\ge\kappa_0$. The three results hold with a common sufficiently small $\eps$ and a common sufficiently large $\kappa_0$; the drifts may have different H\"older exponents.
For two positive bounded solutions $u,v$ on $D$, possibly corresponding to different drifts, define the secant coefficient
\begin{equation}\label{eq:secant}
 c_{u,v}(x)=-\int_0^1 f'\bigl(v(x)+t(u(x)-v(x))\bigr)\,dt.
\end{equation}
In particular, $c_{u,u}=-f'(u)$.

\begin{theorem}\label{thm:apriori}
There exist $\eps>0$ and $C>0$ (and $\kappa_0\ge1$ in the dilation case), with the dependence described above, such that the following holds on the fixed domain $D$, or on every $D=\kappa\Omega$ with $\kappa\ge\kappa_0$. Let $p,r,q\in\bigcup_{0<\alpha<1}\mathcal D_\alpha(D)$ satisfy
\[
 \max\{\norm{p}_\infty,\norm{r}_\infty,\norm{q}_\infty\}<\eps,
\]
and let $u,v$ be any positive bounded solutions of the Dirichlet problem on $D$ for the drifts $p$ and $r$, respectively. Set $c=c_{u,v}$. Then every real-valued $h\in C^2(D)\cap C(\overline D)\cap L^\infty(D)$ with $h=0$ on $\partial D$ and $g=(-\Delta+q\cdot\nabla+c)h\in L^\infty(D)$ satisfies
\begin{equation}\label{eq:apriori}
 \norm{h}_{L^\infty(D)}+\norm{\nabla h}_{L^\infty(D)}
 \le C\norm{g}_{L^\infty(D)}.
\end{equation}
In particular, this estimate applies to the linearized operator at $u$ by taking $v=u$ and $p=r=q$.
\end{theorem}

\begin{corollary}\label{cor:lipschitz}
With the same domain conventions and after decreasing $\eps$ if necessary, let $u_p,u_r$ denote the unique positive bounded solutions corresponding to drifts $p,r$ of norm less than $\eps$. There is a constant $C>0$ such that
\begin{equation}\label{eq:lipschitz}
 \norm{u_p-u_r}_{L^\infty(D)}+\norm{\nabla u_p-\nabla u_r}_{L^\infty(D)}
 \le C\norm{p-r}_{L^\infty(D)}.
\end{equation}
The constant is uniform for $\kappa\ge\kappa_0$ in the dilation case.
\end{corollary}

\begin{theorem}\label{thm:coercivity}
Under the same domain conventions, there exist $\eps>0$ and $\nu>0$ (and $\kappa_0\ge1$ in the dilation case) such that for every $q\in\bigcup_{0<\alpha<1}\mathcal D_\alpha(D)$ with $\norm q_\infty<\eps$ the linearized form at the unique positive bounded solution $u_q$,
\[
 \mathfrak a_q[\varphi]=\int_D\left(|\nabla\varphi|^2+
 (q\cdot\nabla\varphi)\overline\varphi-f'(u_q)|\varphi|^2\right)\,dx,
 \quad \varphi\in H_0^1(D;\mathbb C),
\]
satisfies
\begin{equation}\label{eq:coercivity}
 \operatorname{Re}\mathfrak a_q[\varphi]
 \ge\nu\norm{\varphi}_{H^1(D)}^2
 \qquad(\varphi\in H_0^1(D;\mathbb C)).
\end{equation}
Here $\norm{\varphi}_{H^1(D)}^2=\norm{\varphi}_{L^2(D)}^2+\norm{\nabla\varphi}_{L^2(D)}^2$. The constants have the dependence stated above; no divergence or boundary tangency assumption on $q$ is imposed.
\end{theorem}

The rest of this paper is organized as follows. Section~\ref{sec:preliminaries} contains preliminary estimates, existence results, and a maximum principle. We establish strict stability on AUL epigraphs in Section~\ref{sec:strict-stability} and study local limits and bounded kernels in Section~\ref{sec:compactness}. Sections~\ref{sec:epigraphs}--\ref{sec:dilations} treat the small-drift problem on AUL epigraphs, exterior domains, and large dilations, respectively. In Section~\ref{sec:quantitative}, we prove the uniform a priori estimate, deduce uniqueness, nondegeneracy, and Lipschitz dependence on the drift, and establish uniform coercivity.

Throughout this paper, $B_\rho(x)$ denotes the open ball of radius $\rho$ centered at $x$, and $B_\rho:=B_\rho(0)$. Write $P_q=-\Delta+q\cdot\nabla$. We abbreviate $\norm{\cdot}_{L^2(D)}$ by $\norm{\cdot}_2$ when the domain is clear. We set $\dist(x,\varnothing)=+\infty$. Unless complex-valued functions are specified, Sobolev functions in quadratic forms are real-valued. We denote the modulus of continuity of $f'$ on $[0,1]$ by $\omega_f$, defined for $t\ge0$ by $\omega_f(t)=\sup\{|f'(a)-f'(b)|:a,b\in[0,1],\ |a-b|\le t\}$.

\section{A Priori Estimates, Existence, and a Maximum Principle}\label{sec:preliminaries}

In the convention of~\cite{BR15}, the generalized principal eigenvalue is
\[
 \lambda(L,D)=\sup\{\ell\in\R:\ \exists\psi\in W^{2,d}_{\mathrm{loc}}(D),\ \psi>0,\ L\psi\ge\ell\psi\ \text{a.e. in }D\}.
\]
We use its Rayleigh quotient characterization only for self-adjoint operators $L=-\Delta+V$ with real bounded $V$.
 
\subsection{Estimates uniform in the geometry and the drift}\label{sec:uniform-estimates}

We use the following definition of uniform boundary regularity (cf.~\cite[Definition~A.1]{BGKPP}). An open set $D\subseteq\R^d$ is uniformly $C^{2,\gamma}$ if there exist $r\in(0,1]$ and $M>0$ with the following property. For every $z\in\R^d$ such that $B_{r/8}(z)$ meets $\partial D$, there is a rotation and translation $T$ sending $z$ to the origin such that
\[
 T(D)\cap\bigl(B_r^{d-1}\times(-r,r)\bigr)
 =\bigl\{(\xi',\xi_d)\in B_r^{d-1}\times(-r,r):\xi_d<\psi(\xi')\bigr\},
\]
where $B_r^{d-1}$ is the ball of radius $r$ centered at the origin in $\R^{d-1}$, $\psi\in C^{2,\gamma}(B_r^{d-1})$, $\norm{\psi}_{C^{2,\gamma}(B_r^{d-1})}\le M$, and $\norm{\psi}_{L^\infty(B_r^{d-1})}\le r/4$. If $B_{r/8}(z)$ does not meet $\partial D$, it lies entirely in $D$ or in its complement. The constants $r$ and $M$ are independent of $z$.

The subsequent arguments use local estimates that are uniform over domains with common boundary chart parameters.
In the estimates below, constants involving $q$ depend only on its $L^\infty$ bound; local H\"older continuity is used to obtain classical solutions.
Geometric parameters refer to the common radius of the boundary charts and their uniform $C^{2,\gamma}$ bounds.

\begin{lemma}\label{lem:local-estimates}
Let $D\subseteq\R^d$ be uniformly $C^{2,\gamma}$, let $0<\alpha<1$ and
$q\in C^{0,\alpha}_{\mathrm{loc}}(\overline D;\R^d)$ with $\norm{q}_{L^\infty(D)}\le Q$, and suppose that $c,g\in L^\infty(D)$ with $\norm{c}_{L^\infty(D)}\le C_0$. Assume that $z\in C^2(D)\cap C(\overline D)\cap L^\infty(D)$ satisfies
\[
 (P_q+c)z=g\quad\text{in }D,\qquad
 z=0\quad\text{on }\partial D.
\]
Then $z$ belongs locally to $W^{2,p}$ up to $\partial D$ for every $1<p<\infty$.
There is $r_*>0$, depending only on the geometric parameters, such that
\begin{equation}\label{eq:uniform-local-estimates}
 \sup_{x\in\overline D}
 \norm{z}_{W^{2,p}(D\cap B_{r_*}(x))}
 \le C_p\bigl(\norm{z}_{L^\infty(D)}+\norm{g}_{L^\infty(D)}\bigr).
\end{equation}
Moreover,
\begin{equation}\label{eq:uniform-gradient-estimate}
 \norm{\nabla z}_{L^\infty(D)}
 \le C\bigl(\norm{z}_{L^\infty(D)}+\norm{g}_{L^\infty(D)}\bigr).
\end{equation}
The constants depend only on $d,p,Q,C_0$ and the geometric parameters, and are independent of $\alpha$ and the H\"older seminorms of $q$.
\end{lemma}

\begin{proof}
Set $Z=\norm{z}_{L^\infty(D)}$, $F=g-cz$, and $M=\norm{g}_{L^\infty(D)}+(1+C_0)Z$, so that $P_qz=F$ in $D$ and $\norm{F}_{L^\infty(D)}\le M$. Because $z\in C^2(D)$ and $q$ is continuous, $F=P_qz$ is continuous in $D$, which gives $|F(x)|\le M$ pointwise. If $M=0$, then $Z=0$ and both estimates are trivial. When $D=\R^d$, interior $W^{2,p}$ estimates \cite[Theorem~9.11]{GT} on balls of fixed radius yield \eqref{eq:uniform-local-estimates}, and Sobolev embedding for $p>d$ gives \eqref{eq:uniform-gradient-estimate}. We therefore assume $M>0$ and $\partial D\ne\varnothing$.

Uniform boundary regularity gives $a>0$, depending only on the geometric parameters, such that the distance function
$d_D(x)=\dist(x,\partial D)$ is $C^2$ on the closed boundary strip $\overline{S_a}$, where
$S_a=\{x\in D:0<d_D(x)<a\}$, with $|\nabla d_D|=1$ and a uniform bound on $\norm{\Delta d_D}_{L^\infty(S_a)}$.
Indeed, the common full graph charts and their uniform $C^2$ bounds give a common inner tubular radius, by the normal-coordinate map.
Choose $k>\norm{\Delta d_D}_\infty+Q+1$, and then $A>0$ large enough that
\[
 A(1-e^{-ka})\ge1,\qquad
 Ak e^{-ka}\ge2.
\]
The constants $A,k$ do not depend on $z,g$. The barrier $b=AM(1-e^{-kd_D})$ satisfies
\[
 P_qb=AMk e^{-kd_D}
       \bigl(k-\Delta d_D+q\cdot\nabla d_D\bigr)\ge2M
       \quad\text{in }S_a.
\]
On $\partial S_a$ we have $\pm z\le b$: both vanish where $d_D=0$, while $b\ge M\ge Z$ where $d_D=a$.
Set $v=\pm z-b$ and $\rho(x)=\sqrt{1+|x|^2}$. If $v$ is positive somewhere, then $v-\eta\rho$ remains positive there for sufficiently small $\eta>0$.
Because $v$ is bounded, $v-\eta\rho$ tends to $-\infty$ at infinity and is nonpositive on the boundary; it therefore attains a positive maximum in $S_a$.
But $P_qv\le-M$ and $|P_q\rho|\le d+Q$, so choosing $\eta<M/(d+Q)$ gives $P_q(v-\eta\rho)<0$, contrary to $P_q(v-\eta\rho)\ge0$ at the maximum. Thus
\begin{equation}\label{eq:boundary-linear-growth}
 |z(x)|\le AMk\,d_D(x)\quad (x\in S_a).
\end{equation}

For $p>d$, interior $W^{2,p}$ estimates~\cite[Theorem~9.11]{GT}, Sobolev embedding, and scaling yield
\begin{equation}\label{eq:interior-scaled-gradient}
 |\nabla z(x)|\le C\left(
 r^{-1}\norm{z}_{L^\infty(B_r(x))}
 +r\norm{F}_{L^\infty(B_r(x))}\right)
 \qquad\bigl(B_r(x)\subset D,\ 0<r\le a/4\bigr).
\end{equation}
The rescaled drift is bounded by $Qr\le Qa/4$, so the constant is independent of $r$.
If $s=d_D(x)<a/2$, take $r=s/2$. By \eqref{eq:boundary-linear-growth}, $|z|\le(3/2)AMks$ on $B_r(x)$; substituting in \eqref{eq:interior-scaled-gradient} gives $|\nabla z(x)|\le CM$.
If $d_D(x)\ge a/2$, take $r=a/4$ to obtain the same estimate. This proves \eqref{eq:uniform-gradient-estimate}.

The gradient bound gives local $W^{1,\infty}$ regularity of $z$ near the boundary, where its trace vanishes.
Fix a boundary point and choose a bounded $C^{2,\gamma}$ subdomain $G\subset D$ in the corresponding coordinate neighborhood such that $\partial G$ agrees with $\partial D$ near that point. Write $\Gamma_D=\partial G\cap\partial D$ and $\Gamma_{\mathrm{int}}=\partial G\cap D$.
Choose a smooth cutoff $\chi$ equal to one in a smaller neighborhood of the point and zero near $\Gamma_{\mathrm{int}}$.
Then $\chi z$ has zero trace on $\Gamma_D$ and vanishes near the rest of the boundary, so $\chi z\in H_0^1(G)$. In the weak sense on $G$, we have
\[
 (-\Delta+1)(\chi z)
 =\chi(F-q\cdot\nabla z+z)
   -2\nabla\chi\cdot\nabla z-(\Delta\chi)z=:H\in L^\infty(G).
\]
Since $G$ is a bounded $C^{2,\gamma}$ domain and the zero-order coefficient of $\Delta-1$ is $-1$, $L^p$ existence theory \cite[Theorem~9.15]{GT} gives, for any $p>\max\{d,2\}$, a strong solution $v_p\in W^{2,p}(G)\cap W_0^{1,p}(G)$ of $(-\Delta+1)v_p=H$. Both $v_p$ and $\chi z$ lie in $H_0^1(G)$; testing the equation for $v_p-\chi z$ against $v_p-\chi z$ gives
\[
 \int_G\bigl(|\nabla(v_p-\chi z)|^2+|v_p-\chi z|^2\bigr)\,dx=0,
\]
and hence $v_p=\chi z$. Because $p$ can be taken arbitrarily large and $G$ is bounded, $z$ belongs locally to $W^{2,p}$ up to $\partial D$ for every $1<p<\infty$.

To obtain \eqref{eq:uniform-local-estimates}, fix a boundary coordinate neighborhood $U\Subset V$ in which $\partial D$ is flattened by a uniform $C^{2,\gamma}$ chart. In the flattened coordinates, the transformed principal coefficients remain uniformly elliptic with $C^{1,\gamma}$ bounds controlled by the geometric parameters, while the transformed drift and zero-order coefficients are bounded in terms of $Q,C_0$, and the chart bounds. Applying the local boundary estimate \cite[Theorem~9.13]{GT} to $-\Delta z+q\cdot\nabla z+cz=g$ gives
\[
 \norm{z}_{W^{2,p}(D\cap U)}
 \le C\bigl(\norm{z}_{L^p(D\cap V)}+\norm{g}_{L^p(D\cap V)}\bigr)
 \le C'\bigl(\norm{z}_{L^\infty(D)}+\norm{g}_{L^\infty(D)}\bigr),
\]
where $C'$ depends only on $d,p,Q,C_0$, and the geometric parameters. On interior balls at a fixed distance from $\partial D$, the same bound follows from \cite[Theorem~9.11]{GT}. Choosing $r_*>0$ small enough that each $D\cap B_{r_*}(x)$ is covered by a uniformly bounded number of such interior and boundary neighborhoods yields \eqref{eq:uniform-local-estimates}.
\end{proof}

\subsection{Exterior domains}\label{sec:exterior-estimates}

In this subsection, $\Om=\R^d\setminus K$ is as in Theorem~\ref{thm:main}.

For bounded open sets $U\Subset V$ and for $z$ satisfying the hypotheses of Lemma~\ref{lem:local-estimates} on $\Omega$, that lemma gives the local estimate
\[
 \norm{z}_{W^{2,p}(\Omega\cap U)}
 \le C_{U,V,p}\bigl(\norm{z}_{L^\infty(\Omega)}+\norm{g}_{L^\infty(\Omega)}\bigr).
\]
The local compactness in $C^{1,\beta}$ for $p>d$ and $0<\beta<1-d/p$ follows by covering the compact portion of $\overline\Omega$ with finitely many smaller interior balls and flattened boundary charts. The constants depend on $p,U,V$, the geometry, and bounds for $q,c$, but not on the H\"older seminorms of $q$.

\begin{lemma}\label{lem:bounds}
Let $q \in \mathcal D_\alpha$. Every positive bounded solution $u$ of \eqref{eq:main} satisfies $0 < u < 1$. Moreover, for any fixed $\theta \in (0,1)$, there exist constants $r > 0$ and $Q_\theta > 0$, depending only on $d, f, \theta$, such that every positive bounded solution satisfies
\begin{equation}\label{eq:lower}
\norm{q}_\infty \le Q_\theta, \quad \dist(x,K) > r \quad \Longrightarrow \quad u(x) \ge \theta.
\end{equation}
In addition, whenever $\norm{q}_\infty \le Q_\theta$, problem \eqref{eq:main} admits at least one positive bounded solution.
\end{lemma}

\begin{proof}
We first prove the upper bound $u < 1$. Suppose for contradiction that $S := \sup_\Om u > 1$, and define $\rho(x) = \sqrt{1 + |x|^2}$. Fix $y_0 \in \Om$. For $\eta > 0$ sufficiently small, $(u - \eta\rho)(y_0) > 0$, while $u - \eta\rho = -\eta\rho < 0$ on $\partial\Om$. Since $u$ is bounded and $\rho(x) \to \infty$ as $|x| \to \infty$, we have $(u - \eta\rho)(x) \to -\infty$ as $|x| \to \infty$, so $u - \eta\rho$ attains a positive maximum at some point $x_\eta \in \Om$.

For any fixed $y \in \Om$, the maximality of $x_\eta$ gives $u(x_\eta) \ge u(y) - \eta\rho(y)$. Taking the limit inferior as $\eta \downarrow 0$ and then taking the supremum over $y$, we obtain $u(x_\eta) \to S$. At the maximum point $x_\eta$, we have $\nabla u(x_\eta) = \eta\nabla\rho(x_\eta)$ and $\Delta u(x_\eta) \le \eta\Delta\rho(x_\eta)$. Since $|\nabla\rho| \le 1$ and $\Delta\rho \le d$, it follows from \eqref{eq:main} that
\[
f(u(x_\eta)) \ge -\eta(d + \norm{q}_\infty).
\]
Passing to the limit as $\eta \downarrow 0$ yields $f(S) \ge 0$, which contradicts \eqref{eq:f}. Hence $u \le 1$ in $\Om$. To rule out $u = 1$ at an interior point, consider $v = u - 1$ and define $a(x) = \frac{f(u(x))}{1 - u(x)}$ where $u(x) < 1$, with $a(x) = -f'(1)$ where $u(x) = 1$. Then $a \in L^\infty(\Om)$ is nonnegative and $(\Delta - q\cdot\nabla - a)v = 0$ in $\Om$. If $v$ vanished at some point of $\Om$, the strong maximum principle \cite[Chapter~2]{PW} would imply $v \equiv 0$ in $\Om$, contradicting $v = -1$ on $\partial\Om$. Thus $u < 1$ in $\Om$.

\medskip

Next, we establish \eqref{eq:lower}. Let $\theta \in (0,1)$ and set
\[
a_\theta = \min_{0 \le s \le \theta} \frac{f(s)}{s} > 0,
\]
where $\frac{f(s)}{s}$ is understood as $f'(0)$ at $s = 0$. Since $\lambda_1(B_r) = r^{-2}\lambda_1(B_1)$, we can fix $r > 0$ large enough and then $Q_\theta > 0$ small enough so that
\begin{equation}\label{eq:choice}
2\lambda_1(B_r) + \frac{Q_\theta^2}{2} < a_\theta.
\end{equation}
Let $\phi > 0$ be the first Dirichlet eigenfunction of $-\Delta$ on $B_r$, normalized by $\phi(0) = \max_{B_r}\phi = 1$. For any $x \in \Om$ with $\overline{B_r(x)} \subset \Om$ and any $t \in (0,1]$, define $w_t(y) = t\theta\phi(y - x)^2$. Assume $Q := \norm{q}_\infty \le Q_\theta$. By the Cauchy--Schwarz and Young inequalities, $2\phi\,q\cdot\nabla\phi \le 2|\nabla\phi|^2 + \frac{1}{2}Q^2\phi^2$, and therefore in $B_r(x)$,
\begin{align}\label{eq:square}
P_q w_t
&= t\theta\bigl(2\lambda_1(B_r)\phi^2 - 2|\nabla\phi|^2
       + 2\phi\, q\cdot\nabla\phi\bigr)\notag\\
&\le \left(2\lambda_1(B_r) + \frac{Q^2}{2}\right) w_t
 < a_\theta w_t \le f(w_t).
\end{align}
Set $m(t) = \min_{\overline{B_r(x)}}(u - w_t)$ for $t \in (0,1]$. The function $m$ is continuous on $(0,1]$ because $t \mapsto w_t$ is continuous in $C(\overline{B_r(x)})$, and $m(t) > 0$ for small $t$ since $\min_{\overline{B_r(x)}} u > 0$. Suppose that $m(t) \le 0$ for some $t \in (0,1]$, and let $t_* = \inf\{t \in (0,1] : m(t) \le 0\}$. Then $m(t_*) = 0$. Since $w_{t_*} = 0 < u$ on $\partial B_r(x)$, the minimum $0$ of $u - w_{t_*}$ is attained at an interior point $y_* \in B_r(x)$. At $y_*$, we have $\nabla(u - w_{t_*})(y_*) = 0$ and $\Delta(u - w_{t_*})(y_*) \ge 0$, so $P_q(u - w_{t_*})(y_*) \le 0$. On the other hand, since $w_{t_*}(y_*) = u(y_*) > 0$, \eqref{eq:square} gives
\[
P_q(u - w_{t_*})(y_*) > f(u(y_*)) - f(w_{t_*}(y_*)) = 0,
\]
a contradiction.  Consequently, $m(t) > 0$ for all $t \in (0,1]$. In particular, $u(x) \ge w_1(x) = \theta$, proving \eqref{eq:lower}.

\medskip

It remains to prove existence when $\norm{q}_\infty \le Q_\theta$. Since $K$ is compact, there exists a ball $B = B_r(x)$ with $\overline B \subset \Om$. Let $\underline u$ denote the zero extension of $w_1$ from $B$ to $\Om$ \cite{BL80}. On $\partial B$, we have $w_1 = 0$ and $\partial_\nu w_1 = 2\theta\phi(y - x)\partial_\nu[\phi(y - x)] = 0$, so $\underline u \in C^1_c(\Om)$. For any nonnegative $\zeta \in C_c^\infty(\Om)$, integration by parts gives
\begin{align*}
\int_\Om \bigl(\nabla\underline u\cdot\nabla\zeta
  + (q\cdot\nabla\underline u)\zeta\bigr)\,dy
&= \int_B (P_q w_1)\zeta\,dy
  + \int_{\partial B} (\partial_\nu w_1)\zeta\,dS\\
&\le \int_\Om f(\underline u)\zeta\,dy,
\end{align*}
where the boundary integral vanishes and the inequality follows from \eqref{eq:square} and $f(0) = 0$. Hence $\underline u$ is a weak subsolution, while the constant function $1$ is a supersolution.

\medskip

We carry out monotone iteration between $\underline u$ and $1$ \cite[Sections~6 and~9]{Amann}. Choose $R$ large enough that $K \cup \supp\underline u \subset B_R$, and set $\Om_R = \Om \cap B_R$. Choose $\mu > 1 + \norm{f'}_{L^\infty(0,1)} + Q_\theta^2$ and set $v_0 = \underline u$. For every $v \in H^1_0(\Om_R)$, the bilinear form associated with $P_q + \mu$ satisfies the coercivity estimate
\[
\int_{\Om_R} \bigl(|\nabla v|^2 + (q\cdot\nabla v)v + \mu v^2\bigr)\,dx
\ge \tfrac{1}{2}\norm{\nabla v}_2^2
   + \bigl(\mu - Q_\theta^2/2\bigr)\norm{v}_2^2,
\]
and is bounded on $H^1_0(\Om_R)$. By the Lax--Milgram theorem, we can solve inductively the linear Dirichlet problems
\[
(P_q + \mu)v_{j+1} = f(v_j) + \mu v_j \quad \text{in }\Om_R,
\qquad v_{j+1} = 0 \quad \text{on }\partial\Om_R.
\]
By our choice of $\mu$, the map $s \mapsto f(s) + \mu s$ is strictly increasing on $[0,1]$. Moreover, if $w \in H^1(\Om_R)$ satisfies $(P_q + \mu)w \le 0$ weakly in $\Om_R$ with nonpositive trace on $\partial\Om_R$, then its positive part satisfies $w^+ \in H^1_0(\Om_R)$. Testing with $w^+$ and noting that $w = w^+$ and $\nabla w = \nabla w^+$ almost everywhere on $\{w > 0\}$, the coercivity estimate yields $w^+ = 0$. Applying this comparison principle to the sub- and supersolutions and then to successive iterates gives the monotone sequence
\[
\underline u = v_0 \le v_1 \le v_2 \le \cdots \le 1.
\]
Define $u_R(x) = \lim_{j \to \infty} v_j(x)$ for almost every $x \in \Om_R$. By dominated convergence, $v_{j+1} \to u_R$ and $f(v_j) + \mu v_j \to f(u_R) + \mu u_R$ in $L^2(\Om_R)$. In view of the coercivity estimate above, $v_{j+1}$ converges in $H^1_0(\Om_R)$ to the weak solution of $(P_q + \mu)v = f(u_R) + \mu u_R$ in $\Om_R$, which must coincide with $u_R$. Thus $u_R \in H^1_0(\Om_R)$ satisfies $P_q u_R = f(u_R)$ weakly in $\Om_R$.

\medskip

We improve the regularity of $u_R$ on $\Om_R$ by an $L^p$ bootstrap argument. Set $g_R = f(u_R) - q\cdot\nabla u_R$. If $\nabla u_R \in L^p(\Om_R)$ for some $p \in [2,\infty)$, then $g_R \in L^p(\Om_R)$ since $q$ and $f(u_R)$ are bounded. By \cite[Theorem~9.15]{GT}, the problem $-\Delta v = g_R$ in $\Om_R$ with $v = 0$ on $\partial\Om_R$ admits a strong solution $v \in W^{2,p}(\Om_R) \cap W^{1,p}_0(\Om_R)$. Because $v \in H^1_0(\Om_R)$ solves the same weak equation as $u_R$, we have $v = u_R$ and hence $u_R \in W^{2,p}(\Om_R)$. Define recursively $p_0 = 2$ and $p_{k+1} = d p_k / (d - p_k)$ as long as $p_k < d$. Since $1/p_{k+1} = 1/p_k - 1/d$, Sobolev embedding yields $\nabla u_R \in L^{p_{k+1}}(\Om_R)$ from $u_R \in W^{2,p_k}(\Om_R)$, and after finitely many steps we reach an index $k$ with $p_k \ge d$. If $p_k = d$, Sobolev embedding gives $\nabla u_R \in L^s(\Om_R)$ for all $s \in [2,\infty)$; if $p_k > d$, it gives $\nabla u_R \in L^\infty(\Om_R)$. Applying \cite[Theorem~9.15]{GT} once more, we conclude that $u_R \in W^{2,p}(\Om_R)$ for every $p \in [2,\infty)$.

\medskip

To let $R \to \infty$, fix $p > d$ and bounded open sets $U \Subset V$. Choose $R_0 > 0$ such that $\overline V \subset B_{R_0}$. For all $R \ge R_0$, we cover $\overline\Om \cap \overline U$ by finitely many fixed open sets in $V$ at a positive distance from $\partial B_R$. Since $u_R$ is a $W^{2,p}$ strong solution with zero trace on $\partial\Om \cap V$, and since $0 \le u_R \le 1$, the estimates \cite[Theorems~9.11 and~9.13]{GT} yield a constant $C$ independent of $R$ such that
\[
\norm{u_R}_{W^{2,p}(\Om \cap U)} \le C \qquad (R \ge R_0).
\]
Fix $\beta \in (0, 1 - d/p)$. By compact embedding and a diagonal argument, there is a sequence $R_m \to \infty$ such that $u_{R_m} \to u$ in $C^{1,\beta}_{\mathrm{loc}}(\overline\Om)$ for some function $u$.

For any $\zeta \in C_c^\infty(\Om)$, we have $\supp\zeta \subset \Om_{R_m}$ for $m$ large enough; passing to the limit in the weak formulation of $P_q u_{R_m} = f(u_{R_m})$ shows that $P_q u = f(u)$ weakly in $\Om$. We also obtain $u = 0$ on $\partial\Om$ and $\underline u \le u \le 1$. Because $f(u)$ is locally Lipschitz continuous while $q$ and $\nabla u$ are locally H\"older continuous, the right-hand side $f(u) - q\cdot\nabla u$ of the Poisson equation is locally H\"older continuous, and interior Schauder regularity implies $u \in C^2(\Om)$. The nontrivial subsolution $\underline u$ ensures $u \not\equiv 0$; since $P_q u = f(u) \ge 0$, the strong maximum principle gives $u > 0$ in $\Om$. Thus $u$ is a positive bounded solution of \eqref{eq:main}.
\end{proof}

\medskip

\begin{lemma}\label{lem:mp}
Let $G$ be an open set, possibly unbounded. Assume that $q$ and $c$ are bounded on $G$ and that $c \ge \delta > 0$. If $z \in C^2(G) \cap C(\overline G)$ is bounded from above and satisfies
\[
(-\Delta + q\cdot\nabla + c)z \le 0 \quad \text{in }G,
\qquad z \le 0 \quad \text{on }\partial G,
\]
then $z \le 0$ in $G$.

Moreover, let $\Omega=\R^d\setminus K$ with compact $K \subset B_R$ and set $E_R := \overline\Om \cap \overline{B_R}$. Suppose $q$ and $c$ are bounded on $\Om$, and let $h \in C^2(\Om) \cap C(\overline\Om) \cap L^\infty(\Om)$ vanish on $\partial\Om$. If there exists $\delta > 0$ such that
\begin{equation}\label{eq:linear}
(-\Delta + q\cdot\nabla + c)h = g \quad \text{in }\Om,
\qquad c \ge \delta \quad \text{in }\Om \setminus B_R,
\end{equation}
where $g\in C(\Omega)\cap L^\infty(\Omega)$,
then
\begin{equation}\label{eq:localize}
\norm{h}_{L^\infty(\Om)} \le \max_{E_R}|h|+\delta^{-1}\norm{g}_{L^\infty(\Om)}.
\end{equation}
When $g=0$, equality holds.
\end{lemma}

\begin{proof}
Set $Q = \sup_{x\in G}|q(x)|$. Choose $\sigma > 0$ so small that $\delta - \sigma^2 - Q\sigma > 0$, and consider the barrier function
\[
\Psi(x) = \sum_{j=1}^d \cosh(\sigma x_j).
\]
By direct computation, $\Delta\Psi = \sigma^2\Psi$ and $|\nabla\Psi| \le \sigma\Psi$, which gives
\[
(-\Delta + q\cdot\nabla + c)\Psi
\ge (\delta - \sigma^2 - Q\sigma)\Psi > 0 \quad \text{in }G.
\]
Note also that $\Psi(x) \to +\infty$ as $|x| \to \infty$. Let $\eta > 0$ and suppose that $\sup_G(z - \eta\Psi) > 0$. Because $z$ is bounded above and $z - \eta\Psi \le 0$ on $\partial G$, the supremum is attained at an interior point $x_0 \in G$. At $x_0$, we have $\nabla(z - \eta\Psi)(x_0) = 0$, $\Delta(z - \eta\Psi)(x_0) \le 0$, and $(z - \eta\Psi)(x_0) > 0$. Since $c(x_0) \ge \delta > 0$, it follows that $(P_q + c)(z - \eta\Psi)(x_0) > 0$, contradicting the fact that $(P_q + c)(z - \eta\Psi) < 0$ everywhere in $G$. Hence $z \le \eta\Psi$ in $G$. Letting $\eta \downarrow 0$ yields $z \le 0$ in $G$.

\medskip

To deduce \eqref{eq:localize}, let $M=\max_{\partial B_R}|h|$ and put $G_0=\norm{g}_{L^\infty(\Om)}$. Apply the first assertion to $\pm h-M-G_0/\delta$ on $G=\R^d\setminus\overline B_R$. These functions are nonpositive on the sphere and satisfy
\[
 (P_q+c)(\pm h-M-G_0/\delta)=\pm g-c(M+G_0/\delta)\le0 .
\]
Thus $|h|\le M+G_0/\delta$ outside $B_R$, giving \eqref{eq:localize}; for $g=0$ the reverse inequality is immediate.
\end{proof}

\begin{lemma}\label{lem:ball-subsolution}
Suppose $f$ satisfies \eqref{eq:f}, $D\subseteq\R^d$ is a nonempty connected uniformly $C^{2,\gamma}$ domain, and let $0<\alpha<1$ and
\[
 q\in C^{0,\alpha}_{\mathrm{loc}}(\overline D;\R^d)
 \cap L^\infty(D;\R^d).
\]
Every positive bounded classical solution of
\[
 P_qu=f(u)\quad\text{in }D,\qquad
 u=0\quad\text{on }\partial D
\]
satisfies $0<u\le1$; if $\partial D\ne\varnothing$, then $u<1$ in $D$.

For every $\theta\in(0,1)$ there are $r_\theta,Q_\theta>0$, depending only on $f,\theta,d$, such that
\begin{equation}\label{eq:large-ball-lower-bound}
 \norm{q}_{L^\infty(D)}\le Q_\theta,\qquad
 \overline{B_{r_\theta}(x)}\subset D
 \quad\Longrightarrow\quad u(x)\ge\theta.
\end{equation}
If $D$ contains such a closed ball and $\norm{q}_{L^\infty(D)}\le Q_\theta$, then the problem has at least one positive bounded classical solution.
\end{lemma}

\begin{proof}
The penalized maximum argument of Lemma~\ref{lem:bounds} applies without change on $D$: if $S:=\sup_D u>1$, then at an interior maximum point of $u-\eta\sqrt{1+|x|^2}$ we obtain $f(u)\ge-\eta(d+\norm{q}_\infty)$, and letting $\eta\downarrow0$ gives $f(S)\ge0$, contradicting \eqref{eq:f}. Hence $u\le1$ in $D$. When $\partial D\ne\varnothing$, the strong maximum principle applied to $v=u-1$ as in Lemma~\ref{lem:bounds} gives $u<1$ in $D$.

For \eqref{eq:large-ball-lower-bound}, fix $\theta\in(0,1)$ and choose $r_\theta,Q_\theta>0$ satisfying \eqref{eq:choice}. Let $\phi>0$ be the first Dirichlet eigenfunction of $-\Delta$ on $B_{r_\theta}$, normalized by $\phi(0)=\max_{B_{r_\theta}}\phi=1$. Whenever $\norm{q}_\infty\le Q_\theta$ and $\overline{B_{r_\theta}(x)}\subset D$, the functions $w_t(y)=t\theta\phi(y-x)^2$ ($0<t\le1$) satisfy $P_qw_t<f(w_t)$ in $B_{r_\theta}(x)$ by \eqref{eq:square}. Since the first-contact argument in Lemma~\ref{lem:bounds} takes place solely inside $B_{r_\theta}(x)$, it yields $u(x)\ge w_1(x)=\theta$.

To prove existence when $\overline{B_{r_\theta}(x)}\subset D$ and $\norm{q}_\infty\le Q_\theta$, let $\underline u\in C_c^1(D)$ be the zero extension of $w_1$ outside $B_{r_\theta}(x)$. As in Lemma~\ref{lem:bounds}, both $w_1$ and its normal derivative vanish on $\partial B_{r_\theta}(x)$, so $\underline u$ is a nonzero weak subsolution in $D$, while $1$ is a supersolution. Choose an increasing exhaustion of $D$ by bounded smooth connected subdomains $D_j\Subset D$ such that $\supp\underline u\subset D_j$ for every $j$. On each $D_j$, we have $q\in C^{0,\alpha}(\overline{D_j};\R^d)$ with $\norm{q}_{L^\infty(D_j)}\le Q_\theta$, so the monotone iteration between $\underline u$ and $1$ (with $\mu>1+\norm{f'}_{L^\infty(0,1)}+Q_\theta^2$) and the $L^p$ bootstrap via \cite[Theorem~9.15]{GT} from Lemma~\ref{lem:bounds} carry over verbatim to $D_j$. For every $j$, this yields a solution $u_j\in H_0^1(D_j)\cap W^{2,p}(D_j)$ (for all $1<p<\infty$) of $P_qu_j=f(u_j)$ in $D_j$ satisfying $\underline u\le u_j\le1$. Choosing $p>d$, Sobolev embedding gives $u_j\in C^{1,\beta}(\overline{D_j})$ ($\beta=1-d/p$) with $u_j=0$ on $\partial D_j$, and since $q$ is locally H\"older continuous, interior Schauder regularity implies $u_j\in C^2(D_j)$.

Fix $p>d$. On every compact subset of $D$, the interior $W^{2,p}$ estimates \cite[Theorem~9.11]{GT} bound $u_j$ uniformly in $j$. By compact embedding and a diagonal extraction, a subsequence of $(u_j)$ converges in $C^1_{\mathrm{loc}}(D)$ to a function $u\in W^{2,p}_{\mathrm{loc}}(D)\hookrightarrow C^{1,\beta}_{\mathrm{loc}}(D)$ satisfying $\underline u\le u\le1$ and $P_qu=f(u)$ weakly in $D$. Because $q$ and $\nabla u$ are locally H\"older continuous, interior Schauder regularity gives $u\in C^2(D)$; since $f(u)\ge0$, $\underline u\not\equiv0$, and $D$ is connected, the strong maximum principle implies $u>0$ in $D$.

If $D=\R^d$, the proof is complete. When $\partial D\ne\varnothing$, it remains to verify that $u$ extends continuously by zero to $\partial D$. Using the distance function $d_D$ on the boundary strip $S_a=\{x\in D:0<d_D(x)<a\}$ from the proof of Lemma~\ref{lem:local-estimates}, fix $A,k>0$ independent of $j$ such that the barrier $b=A(1-e^{-kd_D})$ satisfies
\[
 b\ge1\quad\text{on }\{d_D=a\},\qquad
 P_qb\ge1+\max_{[0,1]}f\quad\text{in }S_a.
\]
Since $D_j\Subset D$, we have $\overline{D_j}\cap\partial D=\varnothing$, so $\partial(D_j\cap S_a)\subset(\partial D_j\cap\overline{S_a})\cup(\overline{D_j}\cap\{d_D=a\})$. On $\partial D_j\cap\overline{S_a}$ we have $u_j=0\le b$, while on $\overline{D_j}\cap\{d_D=a\}$ we have $u_j\le1\le b$. Because $P_q(u_j-b)<0$ in $D_j\cap S_a$, the maximum principle forces $u_j\le b$ in $D_j\cap S_a$. Letting $j\to\infty$, we obtain
\[
 0\le u(x)\le Ak\,d_D(x)\qquad (x\in S_a),
\]
which shows that $u$ extends continuously to $0$ on $\partial D$.
\end{proof}

\subsection{Reaction reduction and bounded kernels}\label{sec:reaction-reduction}

In \cite{JW} and~\cite{BG}, the reaction is assumed to lie in $C^{1,\gamma}([0,\infty))$, whereas \eqref{eq:f} requires only local $C^{1,\gamma}$ regularity. Pick a smooth cutoff function $\xi : [0,\infty) \to [0,1]$ such that $\xi = 1$ on $[0,2]$ and $\xi = 0$ on $[3,\infty)$, and set $\widetilde f = \xi f - (1 - \xi)$. Then $\widetilde f \in C^{1,\gamma}([0,\infty))$ satisfies \eqref{eq:f}. By Lemma~\ref{lem:ball-subsolution}, every positive bounded solution associated with $f$ or $\widetilde f$ takes values in $(0,1]$, where $f = \widetilde f$; hence the two problems have the same positive bounded solutions and the same linearized operators.

A bounded kernel function need not belong to $L^2(D)$, so it cannot be inserted directly into a spectral-gap inequality. The following cutoff argument extends the consequence of a positive Dirichlet spectral gap to such functions. See~\cite{BR15,Nordmann} for connections between spectral positivity and maximum principles for self-adjoint operators.

\begin{lemma}\label{lem:bounded-kernel}
Let $D$ be a uniformly $C^{2,\gamma}$ domain and $V\in L^\infty(D)$ be real-valued.
Suppose there is $\mu>0$ such that
\begin{equation}\label{eq:gap}
\int_D\bigl(|\nabla\varphi|^2+V\varphi^2\bigr)
\ge\mu\int_D\varphi^2
\qquad(\varphi\in H_0^1(D)).
\end{equation}
Then every bounded classical solution of $(-\Delta+V)h=0$ in $D$ with $h=0$ on $\partial D$ vanishes identically.
\end{lemma}
\begin{proof}
By Lemma~\ref{lem:local-estimates}, $h\in W_{\mathrm{loc}}^{2,p}(\overline D)$ for every finite $p>1$. Here and below, this notation means local regularity up to $\partial D$ on bounded coordinate neighborhoods.
Choose $\zeta_R\in C_c^\infty(\R^d)$ with $0\le\zeta_R\le1$, $\zeta_R=1$ on $B_R$, $\supp\zeta_R\subset B_{2R}$, and $|\nabla\zeta_R|^2\le C/R^2$.
The boundary trace of $h$ vanishes, so $\zeta_Rh\in H_0^1(D)$. Testing the equation with $\zeta_R^2h$ gives
\[
\int_D\left(|\nabla(\zeta_Rh)|^2+V\zeta_R^2h^2\right)
=\int_D|\nabla\zeta_R|^2h^2.
\]
Set $m(R)=\int_{D\cap B_R}h^2$. Together with \eqref{eq:gap}, the identity gives
\[
m(R)\le\frac{C}{\mu R^2}m(2R).
\]
Iterating, for every $n\ge1$ we obtain
\[
m(R)\le
\left(\frac{C}{\mu R^2}\right)^n
2^{-n(n-1)}m(2^nR)
\le |B_1|\norm{h}_\infty^2R^d
\left(\frac{2^dC}{\mu R^2}\right)^n2^{-n(n-1)}.
\]
Fix $R>0$ and let $n\to\infty$. Then $m(R)=0$, and hence $h\equiv0$.
\end{proof}

\section{Strict Stability on AUL Epigraphs}\label{sec:strict-stability}

Let $\Omega$ be a uniformly $C^{2,\gamma}$ epigraph
\[
  \Omega=\{(x',y)\in\R^{d-1}\times\R:y>\phi(x')\},
  \qquad \phi\in C^{2,\gamma}_{\mathrm{loc}}(\R^{d-1}),
\]
and suppose it satisfies the AUL condition of Definition~\ref{def:aul-epigraph}. Its local limits inherit uniform $C^{2,\gamma}$ boundary regularity.
By \cite[Theorem~4.2]{BG}, the zero-drift problem has a unique positive bounded solution $u_0$, with
\begin{equation}\label{ep:vertical-monotonicity}
  \partial_yu_0>0\quad\text{in }\Omega.
\end{equation}

\begin{proof}[Proof of Theorem~\ref{ep:strict-stability}]
Write $w=\partial_yu_0$. Since $f\in C^{1,\gamma}_{\mathrm{loc}}$, interior regularity gives $u_0\in C^{3,\gamma}_{\mathrm{loc}}(\Omega)$. Differentiating the equation in $y$ gives $L_0w=0$, while \eqref{ep:vertical-monotonicity} gives $w>0$.
For $\zeta\in C_c^\infty(\Omega)$, $w$ has a positive lower bound on $\supp\zeta$. Testing its equation with $\zeta^2/w$ gives the ground-state transform identity (see~\cite[Lemma~2.4]{PT})
\begin{equation}\label{ep:ground-state}
  \mathcal E[\zeta]
  =\int_\Omega w^2\left|\nabla\left(\frac{\zeta}{w}\right)\right|^2
  \ge0.
\end{equation}
Since $0<u_0<1$, the potential $f'(u_0)$ is bounded and $\mathcal E$ is continuous on $H_0^1(\Omega)$. By density of $C_c^\infty(\Omega)$, $\mathcal E[v]\ge0$ for every $v\in H_0^1(\Omega)$.

Proposition~4.4 of \cite{BG} also gives $R_*>0$ and $\delta>0$ such that
\begin{equation}\label{ep:tail-gap}
  \mathcal E[\zeta]\ge\delta\norm{\zeta}_{L^2(\Omega)}^2
  \qquad
  \bigl(\zeta\in C_c^\infty(\Omega\setminus\overline{B}_{R_*})\bigr).
\end{equation}
To obtain this quadratic-form estimate, use the smooth open sets $\Omega_R$ in that proposition, which satisfy
\[
  \Omega\setminus\overline B_{R+1}\subset\Omega_R
 \subset\Omega\setminus\overline B_R.
\]
For sufficiently large $R$, Proposition~4.4 of \cite{BG} gives
a positive lower bound for the generalized principal eigenvalue
of $L_0$ on $\Omega_R$. By \cite[Proposition~2.3(vi)]{BR15},
this quantity equals the infimum of the Dirichlet Rayleigh quotient
for $L_0$ on $\Omega_R$.
Fix such an $R$ and set $R_*=R+1$ to obtain \eqref{ep:tail-gap}. By density, the estimate also holds for functions in $H_0^1(\Omega\setminus\overline{B}_{R_*})$, extended by zero elsewhere.

Suppose \eqref{ep:global-gap} fails. Since $\mathcal E\ge0$, there is a sequence $v_n\in H_0^1(\Omega)$ satisfying
\begin{equation}\label{ep:minimizing-sequence}
  \norm{v_n}_{L^2(\Omega)}=1,
  \qquad \mathcal E[v_n]\longrightarrow0.
\end{equation}
Because the potential is bounded, $(v_n)$ is bounded in $H_0^1(\Omega)$. Passing to a subsequence, write $v_n\rightharpoonup v$ in $H_0^1(\Omega)$. The zero extensions of $v_n$ are also uniformly bounded in $H^1(\R^d)$; after a further subsequence, they converge strongly in $L^2$ on every bounded set to the zero extension of $v$.

To control the $L^2$ mass of $(v_n)$ far from the origin, choose smooth radial functions $\chi_R,\eta_R$ for $R>R_*+1$ such that
\[
  \chi_R^2+\eta_R^2=1,\qquad
  \eta_R=0\ \text{on }B_R,\qquad
  \eta_R=1\ \text{on }\R^d\setminus B_{2R},
\]
with $|\nabla\chi_R|^2+|\nabla\eta_R|^2\le C R^{-2}$, where $C$ is independent of $R$. These functions can be the cosine and sine of a single smooth radial cutoff taking values in $[0,\pi/2]$.
The products $\chi_Rv_n,\eta_Rv_n$ belong to $H_0^1(\Omega)$, and $R>R_*+1$ ensures $\eta_Rv_n\in H_0^1(\Omega\setminus\overline{B}_{R_*})$.
The quadratic form satisfies the IMS localization formula
\[
  \mathcal E[\chi_Rv_n]+\mathcal E[\eta_Rv_n]
  =\mathcal E[v_n]
   +\int_\Omega
      \bigl(|\nabla\chi_R|^2+|\nabla\eta_R|^2\bigr)v_n^2.
\]
Using $\mathcal E[\chi_Rv_n]\ge0$ and \eqref{ep:tail-gap}, we obtain
\begin{equation}\label{ep:tightness}
  \delta\int_{\Omega\setminus B_{2R}}v_n^2
  \le\delta\norm{\eta_Rv_n}_{L^2(\Omega)}^2
  \le\mathcal E[\eta_Rv_n]
  \le\mathcal E[v_n]+\frac{C}{R^2}.
\end{equation}
In \eqref{ep:tightness}, first let $n\to\infty$ with $R$ fixed and then let $R\to\infty$. Combined with local strong $L^2$ convergence, this gives $\norm{v}_{L^2(\Omega)}=1$.
The $L^2$ norms of $v_n$ thus converge to the norm of their weak limit, and $v_n\to v$ strongly in $L^2(\Omega)$. The potential terms converge, and weak lower semicontinuity of the Dirichlet integral gives
\[
  0\le\mathcal E[v]\le\liminf_{n\to\infty}\mathcal E[v_n]=0.
\]

Choose $\zeta_j\in C_c^\infty(\Omega)$ with $\zeta_j\to v$ in $H_0^1(\Omega)$; then $\mathcal E[\zeta_j]\to0$.
On each $O\Subset\Omega$, $w$ has a positive lower bound and $w,\nabla w$ are bounded, so $\zeta_j/w\to v/w$ in $H^1(O)$.
By \eqref{ep:ground-state},
\[
  \int_O w^2\left|\nabla\left(\frac{v}{w}\right)\right|^2=0.
\]
Thus $\nabla(v/w)=0$ almost everywhere in $\Omega$. Since $\Omega$ is connected, $v=cw$ for some constant $c$.

Fix a boundary point $p=(p',\phi(p'))\in\partial\Omega$. By Lemma~\ref{lem:local-estimates} and Sobolev embedding, $u_0$ is $C^1$ up to $\partial\Omega$ near $p$, so $f(u_0)$ is $C^{0,\gamma}$ there; boundary Schauder regularity \cite[Lemma~6.18]{GT} then yields $u_0\in C^{2,\gamma}$ up to $\partial\Omega$ near $p$, making $w$ and $\nabla w$ continuous up to the boundary. Denoting by $\nu$ the outward unit normal to $\partial\Omega$, Hopf's lemma gives $\partial_\nu u_0(p)<0$. Because $u_0$ vanishes on $\partial\Omega$, its tangential derivatives vanish there as well, and therefore
\[
  w(p)=\partial_yu_0(p)
  =-\frac{\partial_\nu u_0(p)}
          {\sqrt{1+|\nabla\phi(p')|^2}}>0.
\]
By continuity, $w$ stays strictly positive on a relatively open boundary patch of positive surface measure near $p$. Both $v$ and $w$ belong to $H^1$ in the corresponding bounded boundary neighborhood, so $v=cw$ also holds in the trace sense. Since $v\in H_0^1(\Omega)$ has zero trace, $c=0$, contradicting $\norm{v}_{L^2(\Omega)}=1$.
This proves \eqref{ep:global-gap}. Lemma~\ref{lem:bounded-kernel} then shows that the bounded classical Dirichlet kernel of $L_0$ is trivial.
\end{proof}

\section{Local Limits and Bounded Kernels}\label{sec:compactness}

On $\R^d$, the unique positive bounded solution of $-\Delta U=f(U)$ is $U\equiv1$, which follows from \eqref{eq:large-ball-lower-bound} applied at an arbitrary point as $\theta\uparrow1$; the linearized operator $-\Delta-f'(1)$ has spectral gap $-f'(1)>0$.
To apply the results of~\cite{BG}, we use the same modification of $f$
as in Section~\ref{sec:preliminaries}. Since every positive bounded solution
takes values in $(0,1]$ by Lemma~\ref{lem:ball-subsolution}, replacing
$f$ by $\widetilde f$ leaves both the solutions and the linearized
operators unchanged.
On a uniformly Lipschitz epigraph $G$ with uniformly $C^{2,\gamma}$ boundary, the zero-drift problem $-\Delta U=f(U)$ in $G$, $U=0$ on $\partial G$, admits a unique positive bounded solution $U^G$ by \cite[Theorem~1.2(d)]{BCN} (see also \cite[Theorem~4.1]{BG}). Combining \cite[Proposition~4.3]{BG} with the Dirichlet Rayleigh quotient characterization \cite[Proposition~2.3(vi)]{BR15} yields the spectral-gap estimate
\begin{equation}\label{eq:model-gap}
\inf_{\varphi\in H_0^1(G)\setminus\{0\}}
\frac{\int_G(|\nabla\varphi|^2-f'(U^G)\varphi^2)\,dx}
{\int_G\varphi^2\,dx}>0.
\end{equation}
The same uniqueness and spectral-gap property hold on every half-space after rotating its boundary to a horizontal hyperplane, and Lemma~\ref{lem:bounded-kernel} implies that the linearized Dirichlet operators on $\R^d$, half-spaces, and these Lipschitz epigraphs all have trivial bounded classical kernels.

Local convergence of domains is understood in the sense of \cite[Definition~A.2]{BGKPP}, with compactness given by \cite[Proposition~A.1]{BGKPP}: every compact subset of the limit open set $D$ lies in the approximating domains $D_n$ for all large $n$, every compact subset of the interior of $\R^d\setminus D$ lies in $\R^d\setminus D_n$ for all large $n$, and near $\partial D$ common local charts express $\partial D_n$ as graphs converging in $C^{2,\beta}$ for each $0<\beta<\gamma$ with uniform $C^{2,\gamma}$ bounds. By Arzel\`a--Ascoli and a diagonal extraction, domains with common uniform $C^{2,\gamma}$ parameters admit a locally convergent subsequence. If $x_n\in D_n$ and $\inf_n\dist(x_n,\partial D_n)>0$, then every local limit of $D_n-x_n$ contains the origin. Because a local limit need not be connected in general, we assume connectedness of $D$ in Lemma~\ref{lem:pointed-compactness} so that a positive lower bound on one ball yields positivity in all of $D$. In Sections~\ref{sec:dilations} and~\ref{sec:epigraphs}, the limits of large dilations are $\R^d$ or half-spaces, while translating along points escaping to infinity in an AUL epigraph yields $\R^d$ or an isometric copy of a uniformly Lipschitz epigraph; when the marked points remain bounded, we pass to the limit on the original domain.

\begin{lemma}\label{lem:pointed-compactness}
Let $(D_n)$ be a sequence of domains with common uniform $C^{2,\gamma}$ parameters that converges locally to a connected domain $D$, and suppose that $B_\delta(0)\subset D_n$ for some $\delta>0$. Let $q_n\in\mathcal D_{\alpha_n}(D_n)$ ($0<\alpha_n<1$) satisfy $\norm{q_n}_\infty\to0$, and let $u_n$ be positive bounded solutions of \eqref{eq:main} on $D_n$. After passing to a subsequence, $u_n$ converges locally to a nonnegative bounded classical solution $U$ of $-\Delta U=f(U)$ in $D$ with $U=0$ on $\partial D$, where the convergence holds in $C^1$ on compact subsets of $D$ and up to $\partial D$ in local boundary coordinates. If $D$ contains balls of arbitrarily large radius, then $U>0$ in $D$.

Suppose further that $D$ contains balls of arbitrarily large radius and that its zero-drift problem has a unique positive bounded Dirichlet solution $U$. If $v_n$ is another sequence of positive bounded solutions of \eqref{eq:main} on $D_n$ for drifts $r_n\in\mathcal D_{\beta_n}(D_n)$ ($0<\beta_n<1$) with $\norm{r_n}_\infty\to0$, then both full sequences $(u_n)$ and $(v_n)$ converge locally to $U$. Let $b_n\in\mathcal D_{\sigma_n}(D_n)$ with $\norm{b_n}_\infty\to0$, where $0<\sigma_n<1$. Moreover, if $h_n\in C^2(D_n)\cap C(\overline{D_n})\cap L^\infty(D_n)$ satisfy $\norm{h_n}_\infty\le1$, $h_n=0$ on $\partial D_n$, and
\begin{equation}\label{eq:moving-linear}
(-\Delta+b_n\cdot\nabla+c_n)h_n=g_n\quad\text{in }D_n,\qquad \norm{g_n}_\infty\to0,
\end{equation}
where
\[
c_n=-f'(u_n)
\quad\text{or}\quad
c_n=-\int_0^1f'\bigl(v_n+t(u_n-v_n)\bigr)\,dt,
\]
then, along a subsequence, $h_n$ converges locally to a bounded classical solution $h$ of
\[
(-\Delta-f'(U))h=0\quad\text{in }D,\qquad
h=0\quad\text{on }\partial D,
\]
with $|h|\le1$ in $D$. If $|h_n(0)|\ge1/2$ for all $n$, then $|h(0)|\ge1/2$.
\end{lemma}

\begin{proof}
By Lemma~\ref{lem:ball-subsolution}, we have $0<u_n\le1$ in $D_n$, so $|f(u_n)|\le\norm{f}_{L^\infty(0,1)}$. Fix $p>d$. The uniform local $W^{2,p}$ estimates of Lemma~\ref{lem:local-estimates} provide compactness in $C^{1,\beta}$ ($0<\beta<1-d/p$) on interior compact subsets of $D$; pulling $u_n$ back to fixed half-cylinders via the uniformly $C^{2,\gamma}$ boundary charts gives the same compactness up to $\partial D$. By a diagonal extraction, a subsequence of $(u_n)$ converges locally in $C^1$ to a limit $U$ satisfying $0\le U\le1$ in $D$ and $U=0$ on $\partial D$.

For any $\zeta\in C_c^\infty(D)$, we have $\supp\zeta\subset D_n$ for all large $n$, and testing the equation for $u_n$ against $\zeta$ gives
\[
\int_{D_n}\nabla u_n\cdot\nabla\zeta\,dx
+\int_{D_n}(q_n\cdot\nabla u_n)\zeta\,dx
=\int_{D_n}f(u_n)\zeta\,dx.
\]
Since $\nabla u_n$ is uniformly bounded on $\supp\zeta$ and $\norm{q_n}_\infty\to0$, the drift integral tends to zero as $n\to\infty$, so $-\Delta U=f(U)$ weakly in $D$. Interior Schauder regularity then gives $U\in C^2(D)$. If $D$ contains balls of arbitrarily large radius, let $r_{1/2},Q_{1/2}$ be the constants of Lemma~\ref{lem:ball-subsolution} for $\theta=1/2$, and pick a closed ball $\overline{B_{r_{1/2}}(z)}\subset D$ at positive distance from $\R^d\setminus D$. For sufficiently large $n$, we have $\overline{B_{r_{1/2}}(z)}\subset D_n$ and $\norm{q_n}_\infty\le Q_{1/2}$, so \eqref{eq:large-ball-lower-bound} gives $u_n(z)\ge1/2$ and thus $U(z)\ge1/2$. Since $f(U)\ge0$ and $D$ is connected, the strong maximum principle implies $U>0$ in $D$.

Suppose now that $U$ is the unique positive bounded zero-drift solution on $D$. By the argument just proved, every subsequence of $(u_n)$ or $(v_n)$ has a further subsequence converging locally to $U$, applying the same argument to $v_n$ with drift $r_n$, so the full sequences $(u_n)$ and $(v_n)$ both converge locally to $U$. Because $f'$ is continuous on $[0,1]$, either choice of $c_n$ satisfies $\norm{c_n}_\infty\le\norm{f'}_{L^\infty(0,1)}$ and converges locally uniformly to $-f'(U)$ on $D$ and up to $\partial D$ in local boundary charts. Applying Lemma~\ref{lem:local-estimates} to \eqref{eq:moving-linear} and extracting a diagonal subsequence, we obtain a limit $h$ with $|h|\le1$ and $h=0$ on $\partial D$ such that $h_n\to h$ locally in $C^1$. The integrals against $b_n\cdot\nabla h_n$ and $g_n$ tend to zero on every compactly supported test function, by the uniform local gradient bounds and the vanishing supremum norms. Passing to the limit in the weak formulation of \eqref{eq:moving-linear} gives $(-\Delta-f'(U))h=0$ weakly in $D$, and interior Schauder regularity gives $h\in C^2(D)$. Finally, since $B_\delta(0)\subset D_n$, local uniform convergence near the origin preserves $|h(0)|\ge1/2$ whenever $|h_n(0)|\ge1/2$.
\end{proof}

\section{Small Drift on AUL Epigraphs}
\label{sec:epigraphs}

Let $\Omega$ be as in Theorem~\ref{thm:epigraph}, and let $u_0$, $L_0$ be as in Theorem~\ref{ep:strict-stability}.

\begin{lemma}\label{lem:epigraph-obstruction}
Let $s_n,r_n,q_n\in\bigcup_{0<\alpha<1}\mathcal D_\alpha(\Omega)$ have supremum norms tending to zero. Let $u_n,v_n$ be positive bounded solutions for $s_n,r_n$, respectively (allowing $u_n=v_n$), and set $c_n=c_{u_n,v_n}$. There is no sequence $h_n\in C^2(\Omega)\cap C(\overline\Omega)\cap L^\infty(\Omega)$ satisfying
\begin{equation}\label{ep:difference-equation}
 (-\Delta+q_n\cdot\nabla+c_n)h_n=g_n\quad\text{in }\Omega,\qquad
 h_n=0\quad\text{on }\partial\Omega,
 \qquad \norm{h_n}_\infty=1,\quad \norm{g_n}_\infty\to0.
\end{equation}
\end{lemma}
\begin{proof}
Suppose such a sequence exists. Then $\norm{h_n}_\infty=1$ and $\norm{c_n}_\infty\le\norm{f'}_{L^\infty(0,1)}$.
Since $h_n,q_n,c_n,g_n$ are uniformly bounded, \eqref{eq:uniform-gradient-estimate} of Lemma~\ref{lem:local-estimates} gives $\norm{\nabla h_n}_{L^\infty(\Omega)}\le C$.
Choose $x_n\in\Omega$ with $|h_n(x_n)|\ge1/2$, and let $p_n\in\partial\Omega$ be a nearest boundary point.
Since $(p_n,x_n]\subset\Omega$ and $h_n(p_n)=0$, applying the mean-value theorem along the segment gives $1/2\le|h_n(x_n)|\le C|x_n-p_n|$. Thus
\begin{equation}\label{ep:interior-centers}
  \dist(x_n,\partial\Omega)\ge\rho:=\frac{1}{2C}>0.
\end{equation}
After passing to a subsequence, either $(x_n)$ is bounded or $|x_n|\to\infty$.

If $(x_n)$ is bounded, pass to a subsequence with $x_n\to x_\infty$. Estimate \eqref{ep:interior-centers} gives $\dist(x_\infty,\partial\Omega)\ge\rho>0$, so $x_\infty\in\Omega$ and $B_\rho(x_\infty)\subset\Omega$.
The domain $\Omega$ is connected and contains balls of arbitrarily large radius. Its zero-drift positive bounded solution is uniquely determined as $u_0$ by \cite[Theorem~4.2]{BG}. Translate the origin to $x_\infty$ (translating the three drifts and residual as well) and apply Lemma~\ref{lem:pointed-compactness} to the constant domain sequence $D_n=\Omega-x_\infty$. Passing to a subsequence and returning to the original coordinates, we find that $u_n,v_n$ converge locally to $u_0$ and $h_n$ converges locally to a bounded classical solution $h$ satisfying
\[
  L_0h=0\quad\text{in }\Omega,\qquad
  h=0\quad\text{on }\partial\Omega,
  \qquad \norm{h}_\infty\le1.
\]
Local uniform convergence and $x_n\to x_\infty$ also give $|h(x_\infty)|\ge1/2$, contradicting Theorem~\ref{ep:strict-stability}.

If $|x_n|\to\infty$, set $\Omega_n=\Omega-x_n$ and translate $u_n,v_n,h_n,q_n,s_n,r_n,g_n$ by $x_n$ as well. By \eqref{ep:interior-centers}, we have $B_\rho(0)\subset\Omega_n$, so by the compactness of boundary graphs recalled in Section~\ref{sec:compactness}, a subsequence of $(\Omega_n)$ converges locally to a nonempty open set $D$ containing $0$. By Definition~\ref{def:aul-epigraph}, $D$ is either $\R^d$ or isometric to a uniformly Lipschitz epigraph with uniformly $C^{2,\gamma}$ boundary; in either case $D$ is connected and contains balls of arbitrarily large radius, and Section~\ref{sec:compactness} gives a unique positive bounded zero-drift solution $U$ on $D$ (with $U\equiv1$ when $D=\R^d$). Applying Lemma~\ref{lem:pointed-compactness} to the translated sequences, we pass to a further subsequence along which the translated nonlinear solutions both converge locally to $U$, while the translated functions $h_n$ converge locally to a bounded classical solution $h$ of
\begin{equation}\label{ep:limit-kernel}
  -\Delta h-f'(U)h=0\quad\text{in }D,
  \qquad h=0\quad\text{on }\partial D,
  \qquad \norm{h}_\infty\le1,
  \qquad |h(0)|\ge1/2
\end{equation}
(omitting the boundary condition when $D=\R^d$). If $D=\R^d$ and $U\equiv1$, then $-f'(1)>0$ and
\[
  \int_{\R^d}\bigl(|\nabla\varphi|^2-f'(1)\varphi^2\bigr)\,dx
  \ge -f'(1)\norm{\varphi}_{L^2(\R^d)}^2
  \qquad\bigl(\varphi\in H^1(\R^d)\bigr).
\]
If $D$ is isometric to a uniformly Lipschitz epigraph, then \eqref{eq:model-gap} in Section~\ref{sec:compactness} gives a positive Dirichlet spectral gap after the corresponding isometry, and invariance of the Rayleigh quotient under Euclidean isometries transfers this gap back to $-\Delta-f'(U)$ on $D$. In either case, Lemma~\ref{lem:bounded-kernel} forces $h\equiv0$, contradicting \eqref{ep:limit-kernel}. This excludes the normalized sequences of the lemma.

\end{proof}

\section{Proofs for Exterior Domains}\label{sec:exterior}

In this section, $\Omega=\R^d\setminus K$ is as in Theorem~\ref{thm:main}.

Let $u_0$ be the unique positive bounded solution of \eqref{eq:main} for $q = 0$ given by \cite[Theorem~1.1]{JW}. By \cite[Theorem~1.2]{JW}, the linearized Dirichlet problem at $u_0$ has only the zero bounded solution:
\begin{equation}\label{eq:JW}
\left.
\begin{gathered}
-\Delta h - f'(u_0)h = 0 \quad \text{in }\Om, \qquad h = 0 \quad \text{on }\partial\Om,\\
h \in C^2(\Om) \cap C(\overline\Om) \cap L^\infty(\Om)
\end{gathered}
\right\} \ \Longrightarrow \ h = 0.
\end{equation}
Since $f'$ is continuous and $f'(1) < 0$, there exist $\theta \in (0,1)$ and $\delta > 0$ such that
\begin{equation}\label{eq:negative}
f'(s) \le -\delta \qquad \text{for all } s \in [\theta,1].
\end{equation}
Let $r > 0$ and $Q_\theta > 0$ be the constants given by Lemma~\ref{lem:bounds} corresponding to this $\theta$. Because $K$ is compact, we can fix $R > 0$ large enough that $K \subset B_R$ and $\dist(x,K) > r$ for all $|x| \ge R$. In view of \eqref{eq:lower}, whenever $\norm{q}_\infty \le Q_\theta$, every positive bounded solution $u$ of \eqref{eq:main} satisfies $\theta \le u(x) < 1$ on $\Om \setminus B_R$.
Set $E_R=\overline\Omega\cap\overline B_R$.

For the coercivity estimate, we use the strict radial monotonicity from~\cite[(1.5)]{JW}:
\[
 w(x)=(x-x_*)\cdot\nabla u_0(x)>0\qquad(x\in\Omega).
\]
\begin{lemma}\label{lem:ext-gap}
There exists $\mu>0$, depending only on $f$ and $\Omega$, such that
\begin{equation}\label{eq:ext-gap}
 \int_\Omega(|\nabla\varphi|^2-f'(u_0)\varphi^2)\,dx
 \ge\mu\norm{\varphi}_{L^2(\Omega)}^2\qquad(\varphi\in H_0^1(\Omega)).
\end{equation}
\end{lemma}
\begin{proof}
Write $L_0=-\Delta-f'(u_0)$ and $E_0[\varphi]=\int_\Omega(|\nabla\varphi|^2-f'(u_0)\varphi^2)\,dx$. The local regularity of $u_0$ permits differentiation, and
\[
 \Delta((x-x_*)\cdot\nabla u_0)=(x-x_*)\cdot\nabla\Delta u_0+2\Delta u_0
\]
gives $L_0w=2f(u_0)>0$. Testing this equation against $\varphi^2/w$ for real $\varphi\in C_c^\infty(\Omega)$ gives
\[
 E_0[\varphi]=\int_\Omega w^2\left|\nabla\left(\frac{\varphi}{w}\right)\right|^2
  +\int_\Omega\frac{2f(u_0)}w\,\varphi^2\ge0.
\]
The identity follows by expansion of the square and integration by parts; all quotients are bounded on the support of the test function. By density and boundedness of $f'(u_0)$, $E_0$ is nonnegative on $H_0^1(\Omega)$.

If~\eqref{eq:ext-gap} fails, choose a sequence $\varphi_n\in C_c^\infty(\Omega)$ with $\norm{\varphi_n}_2=1$ and $E_0[\varphi_n]\to0$. The sequence of zero extensions is bounded in $H^1(\R^d)$, so a subsequence converges weakly there and strongly in $L^2$ on each bounded ball to a zero extension of some $\varphi\in H_0^1(\Omega)$. On every compact subset of $\Omega$, the continuous weight $2f(u_0)/w$ has a strictly positive minimum. The identity above implies $\varphi=0$ on every such compact subset, hence in $\Omega$. In particular, $\int_{\Omega\cap B_R}\varphi_n^2\to0$. With $M=\norm{f'}_{L^\infty([0,1])}$, \eqref{eq:negative} and the lower bound above at $q=0$ give
\[
 E_0[\varphi_n]\ge\delta\int_{\Omega\setminus B_R}\varphi_n^2-M\int_{\Omega\cap B_R}\varphi_n^2\longrightarrow\delta>0,
\]
contradicting the choice of $\varphi_n$. This proves the gap.
\end{proof}

\paragraph{Convergence of solutions as $q \to 0$.}
For any $q_n\in\mathcal D_{\alpha_n}$ ($0<\alpha_n<1$) with $\norm{q_n}_\infty\to0$, every sequence of positive bounded solutions $u_n$ for $q_n$ converges to $u_0$ locally in $C^1$, up to the boundary. Indeed, translate a fixed interior point to the origin and apply Lemma~\ref{lem:pointed-compactness} on the constant domain sequence: the exterior domain contains balls of arbitrarily large radius, and its zero-drift solution is unique by~\cite[Theorem~1.1]{JW}. Applying the full-sequence assertion with $v_n=u_n$ gives the claim.

\paragraph{Normalized solutions of linear equations.}
Write $M = \norm{f'}_{L^\infty(0,1)}$. Take $q_n\in\mathcal D_{\alpha_n}$ ($0<\alpha_n<1$) with $\norm{q_n}_\infty\to0$, and suppose $c_n$ are continuous functions with $|c_n| \le M$ in $\Om$, $c_n \ge \delta$ on $\Om \setminus B_R$, and $c_n \to -f'(u_0)$ locally uniformly on $\overline\Om$. No sequence $h_n \in C^2(\Om) \cap C(\overline\Om) \cap L^\infty(\Om)$ can satisfy
\begin{equation}\label{eq:diff}
(-\Delta + q_n\cdot\nabla + c_n)h_n = g_n, \qquad
h_n|_{\partial\Om} = 0, \qquad \norm{h_n}_\infty = 1,\qquad \norm{g_n}_\infty\to0.
\end{equation}

Suppose instead that such $h_n$ exist. Lemma~\ref{lem:mp} produces points $x_n \in E_R$ with $|h_n(x_n)|\ge1-\delta^{-1}\norm{g_n}_\infty$. Since $q_n,c_n,g_n$ are uniformly bounded and $|h_n|\le1$, Lemma~\ref{lem:local-estimates} gives, for any bounded open sets $U \Subset V$,
\[
\norm{h_n}_{W^{2,p}(\Om \cap U)} \le C_{U,V,p}.
\]
Choosing $p > d$ and extracting a diagonal subsequence, we find $h \in C^1_{\mathrm{loc}}(\overline\Om)$ such that $h_n \to h$ in $C^1_{\mathrm{loc}}(\overline\Om)$. In particular, $|h| \le 1$ and $h = 0$ on $\partial\Om$. Since $E_R$ is compact, after passing to a further subsequence we have $x_n \to x_\infty \in E_R$. Together with uniform convergence on $E_R$,
\[
|h_n(x_n) - h(x_\infty)|
\le \norm{h_n - h}_{C(E_R)} + |h(x_n) - h(x_\infty)| \longrightarrow 0,
\]
so $|h(x_\infty)| = 1$.

\medskip

For any $\zeta \in C_c^\infty(\Om)$, testing \eqref{eq:diff} against $\zeta$ yields
\[
\int_\Om \nabla h_n\cdot\nabla\zeta
+ \int_\Om (q_n\cdot\nabla h_n)\zeta
+ \int_\Om c_n h_n \zeta = \int_\Om g_n\zeta.
\]
As $n \to \infty$, $\nabla h_n \to \nabla h$ and $c_n h_n \to -f'(u_0)h$ uniformly on $\supp\zeta$, while the middle integral vanishes because $\norm{q_n}_\infty \to 0$ and $\nabla h_n$ stays bounded on $\supp\zeta$. The right-hand side tends to zero by $\norm{g_n}_\infty\to0$. Hence $-\Delta h - f'(u_0)h = 0$ weakly in $\Om$. Since $f'(u_0)h$ is locally H\"older continuous, interior Schauder regularity puts $h$ in $C^2(\Om)$. Then \eqref{eq:JW} forces $h \equiv 0$, impossible in view of $|h(x_\infty)| = 1$.

\medskip

\section{Small Drift on Large Dilations}\label{sec:dilations}

Let $\Omega\subseteq\R^d$ be the fixed domain in Theorem~\ref{thm:dilations}. When we center the dilated domains $\kappa_n\Omega$ ($\kappa_n\to\infty$) at a sequence of interior points and rotate coordinates appropriately, a subsequence of the rescaled boundaries either recedes to infinity or flattens onto a hyperplane, while translations and orthogonal transformations preserve the $L^\infty$ norm of the drift. Figure~\ref{fig:dichotomy} depicts these two limiting cases alongside the bounded and escaping point regimes for AUL epigraphs in Section~\ref{sec:epigraphs}.

\par
\begingroup
\newsavebox{\dichotomygraphic}
\newsavebox{\dichotomycaption}
\newdimen\dichotomyheight
\newdimen\dichotomyavailable
\sbox{\dichotomygraphic}{%
\begin{tikzpicture}[
  >=Stealth,
  font=\footnotesize,
  panel/.style={rounded corners=2.5pt, draw=black!25, line width=0.6pt},
  domfill/.style={fill=blue!6},
  bdry/.style={draw=blue!55!black, line width=1pt},
  pt/.style={circle, fill=red!65!black, inner sep=1.5pt},
  ball/.style={draw=red!55!black, densely dashed, line width=0.65pt},
  limbox/.style={
    rounded corners=2pt, draw=black!35, fill=black!3,
    line width=0.55pt, align=center, font=\scriptsize,
    text width=3.00cm, minimum height=1.52cm, inner sep=2pt
  },
  badge/.style={
    circle, draw=black!65, fill=white, inner sep=0.9pt,
    font=\scriptsize\bfseries
  }
]

\begin{scope}
  \draw[panel] (0,0.000) rectangle (6.8,4.883);
  \node[font=\small\bfseries, align=center] at (3.4,5.238)
    {(a) Large dilations\\[-1pt]
     \normalfont\footnotesize $D_n=\kappa_n\Omega$, $\kappa_n\to\infty$};

  \path[domfill]
    plot[domain=0.25:6.55,samples=127]
      (\x,{2.458+0.0924*cos((\x-1.75)*360/3.1)})
    -- (6.55,4.729) -- (0.25,4.729) -- cycle;
  \draw[bdry]
    plot[domain=0.25:6.55,samples=127]
      (\x,{2.458+0.0924*cos((\x-1.75)*360/3.1)});
  \node[anchor=west, text=blue!55!black] at (0.35,4.514) {$D_n$};
  \node[font=\scriptsize, text=black!65] at (4.12,4.514)
    {Coordinates: $E_n=O_n(D_n-x_n)$};
  \node[text=blue!55!black] at (6.13,2.227) {$\partial D_n$};

  \draw[ball] (1.75,3.883) circle (0.32);
  \draw[<->, densely dashed, draw=black!65]
    (1.75,3.821) -- (1.75,2.550);
  \node[anchor=west, font=\scriptsize] at (1.87,3.136)
    {$\ell_n\to\infty$};
  \node[pt] at (1.75,3.883) {};
  \node[anchor=east, font=\scriptsize] at (1.22,3.883) {$x_n$};
  \node[badge] at (1.75,4.314) {1};

  \draw[ball] (4.85,3.305) circle (0.32);
  \draw[draw=black!75, line width=0.7pt] (4.85,2.550) -- (4.85,3.243);
  \draw[draw=black!75, line width=0.5pt]
    (4.85,2.651) -- (4.98,2.651) -- (4.98,2.550);
  \node[circle, fill=blue!55!black, inner sep=1.1pt] at (4.85,2.550) {};
  \node[below=2pt, font=\scriptsize, text=blue!55!black]
    at (4.85,2.550) {$p_n$};
  \node[anchor=west, font=\scriptsize] at (4.99,2.843)
    {$\ell_n\to\ell\ge\delta$};
  \node[pt] at (4.85,3.305) {};
  \node[anchor=east, font=\scriptsize] at (4.32,3.305) {$x_n$};
  \node[badge] at (4.85,3.790) {2};

  \draw[->, line width=0.7pt, draw=black!60] (1.70,2.150) -- (1.70,1.760);
  \draw[->, line width=0.7pt, draw=black!60] (5.10,2.150) -- (5.10,1.760);
  \node[limbox] at (1.70,0.960) {%
    \textbf{(1)} Boundary recedes\\[2pt]
    $E=\R^d$, $U\equiv1$\\
    Gap $-f'(1)>0$};
  \node[limbox] at (5.10,0.960) {%
    \textbf{(2)} Finite distance\\[2pt]
    $E=H_\ell=\{y_d>-\ell\}$\\
    Positive gap: \cite[Prop.~4.3]{BG}};
\end{scope}

\begin{scope}[xshift=7.6cm]
  \draw[panel] (0,0.000) rectangle (6.8,4.883);
  \node[font=\small\bfseries, align=center] at (3.4,5.238)
    {(b) Fixed AUL epigraph\\[-1pt]
     \normalfont\footnotesize $\Omega=\{(x',y):y>\phi(x')\}$};

  \path[domfill]
    plot[domain=0.25:6.55,samples=127]
      (\x,{2.535+0.1309*sin(110*\x)+0.0231*\x})
    -- (6.55,4.729) -- (0.25,4.729) -- cycle;
  \draw[bdry]
    plot[domain=0.25:6.55,samples=127]
      (\x,{2.535+0.1309*sin(110*\x)+0.0231*\x});
  \node[anchor=west, text=blue!55!black] at (0.35,4.514) {$\Omega$};
  \node[font=\scriptsize, text=black!65] at (2.1,4.514) {$(x_n)$ bounded};
  \node[font=\scriptsize, text=black!65] at (5.35,4.514) {$|x_n|\to\infty$};
  \node[text=blue!55!black, font=\scriptsize] at (5.68,2.289) {$y=\phi(x')$};

  \draw[ball] (1.90,3.613) circle (0.32);
  \draw[dotted, line width=0.75pt, draw=red!55!black]
    (0.75,3.936) .. controls (1.12,3.836) and (1.50,3.682) .. (1.90,3.613);
  \node[circle, fill=red!45!white, inner sep=1.1pt] at (0.75,3.936) {};
  \node[circle, fill=red!55!white, inner sep=1.1pt] at (1.24,3.782) {};
  \node[pt] at (1.90,3.613) {};
  \node[font=\scriptsize] at (1.85,4.090) {$x_n\to x_\infty$};
  \node[badge] at (2.55,3.613) {1};

  \draw[ball] (4.75,3.613) circle (0.32);
  \node[pt] at (4.75,3.613) {};
  \node[anchor=east, font=\scriptsize] at (4.22,3.613) {$x_n$};
  \draw[->, line width=0.75pt, draw=red!65!black]
    (4.83,3.644) -- (6.12,4.152);
  \node[badge] at (4.75,4.090) {2};

  \draw[->, line width=0.7pt, draw=black!60] (1.70,2.150) -- (1.70,1.760);
  \draw[->, line width=0.7pt, draw=black!60] (5.10,2.150) -- (5.10,1.760);
  \node[limbox] at (1.70,0.960) {%
    \textbf{(1)} Bounded points\\[2pt]
    Domain $\Omega$, solution $u_0$\\
    Positive gap: Thm.~\ref{ep:strict-stability}};
  \node[limbox] at (5.10,0.960) {%
    \textbf{(2)} Escaping points\\[2pt]
    $\R^d$ or a Lipschitz\\
    epigraph up to isometry\\
    Gap: Section~\ref{sec:compactness}};
\end{scope}
\end{tikzpicture}%
}
\setbox\dichotomycaption=\vbox{%
  \hsize=\linewidth
  \captionsetup{font=footnotesize,skip=4pt,hypcap=false}%
  
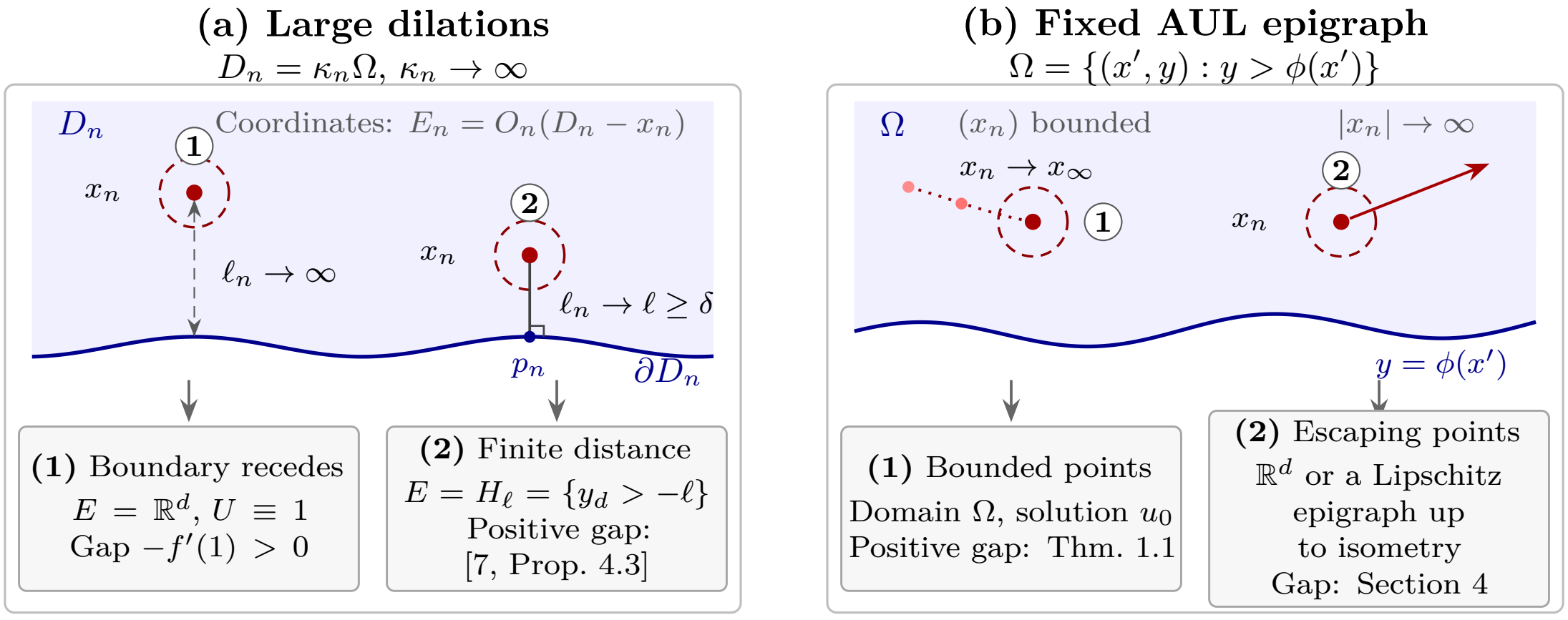
\captionof{figure}{Marked points in contradiction sequences and their local limits (schematic local geometry). The points $x_n$ are chosen so that $|h_n(x_n)|\ge 1/2$, where $\norm{h_n}_\infty=1$ and $\norm{g_n}_\infty\to0$. By the uniform gradient estimate, $x_n$ stays at a uniformly positive distance from the boundary, and all limits are taken along subsequences. (a) For large dilations, we set $E_n=O_n(D_n-x_n)$ with orthogonal matrices $O_n$; depending on whether $\ell_n=\dist(x_n,\partial D_n)$ diverges or stays bounded, the local limit is $\R^d$ or a half-space $H_\ell$. (b) For a fixed AUL epigraph, bounded sequences $(x_n)$ yield a limit on $\Omega$, whereas $|x_n|\to\infty$ gives $\R^d$ or an isometric copy of a uniformly Lipschitz epigraph.}
  \label{fig:dichotomy}%
}
\dichotomyheight=\dimexpr\ht\dichotomygraphic+\dp\dichotomygraphic\relax
\dichotomyavailable=\dimexpr\pagegoal-\pagetotal-\ht\dichotomycaption-\dp\dichotomycaption-18pt\relax
\ifdim\dichotomyavailable<0.72\dichotomyheight
  \dichotomyavailable=\dichotomyheight
\fi
\ifdim\dichotomyavailable>\dichotomyheight
  \dichotomyavailable=\dichotomyheight
\fi
\noindent\vbox{%
  \vskip 3pt
  \hbox to \linewidth{\hss\resizebox*{!}{\dichotomyavailable}{\usebox{\dichotomygraphic}}\hss}%
  \box\dichotomycaption
  \vskip 3pt
}\par
\endgroup

\Needspace{8\baselineskip}
\begin{lemma}\label{lem:dilated-limits}
Suppose $\kappa_n\to\infty$, set $D_n=\kappa_n\Omega$, and take
$x_n\in D_n$. After passing to a subsequence, there are orthogonal matrices $O_n$ such that the domains
\[
 E_n=O_n(D_n-x_n)
\]
have one of the following two limits:
\begin{enumerate}
\item[$(1)$] If $\dist(x_n,\partial D_n)\to\infty$, then
  $E_n\to\R^d$ locally;
\item[$(2)$] If $\dist(x_n,\partial D_n)\to\ell\in[0,\infty)$, then
  $E_n\to H_\ell:=\{y\in\R^d:y_d>-\ell\}$ locally in boundary coordinates.
\end{enumerate}
In the second case, the boundary graphs converge in $C^{2,\beta}$
on every fixed bounded set for each $0<\beta<\gamma$. If, in
addition, $\dist(x_n,\partial D_n)\ge\delta>0$,
then $\ell\ge\delta$ and $0\in H_\ell$.
\end{lemma}

\begin{proof}
If $\partial\Omega=\varnothing$, then $\Omega=\R^d$ by nonemptiness and connectedness, and the first alternative holds trivially with $O_n=I$. Assume now that $\partial\Omega\ne\varnothing$, set $\ell_n=\dist(x_n,\partial D_n)$, and pass to a subsequence so that either $\ell_n\to\infty$ or $\ell_n\to\ell\in[0,\infty)$. If $\ell_n\to\infty$, every ball of fixed radius centered at $x_n$ is contained in $D_n$ for all large $n$, so taking $O_n=I$ gives $E_n\to\R^d$ locally.

Suppose instead that $\ell_n\to\ell<\infty$, and let $p_n\in\partial D_n$ be a nearest boundary point to $x_n$. Because $\Omega$ is uniformly $C^{2,\gamma}$, there is a fixed scale $r>0$ such that, after translating the origin to $p_n/\kappa_n$ and applying an orthogonal matrix $O_n$ that maps the inward unit normal of $\partial\Omega$ at $p_n/\kappa_n$ to $e_d$, the domain $\Omega$ is described inside the coordinate cylinder $B'_r\times(-r,r)$ ($B'_r\subset\R^{d-1}$) as $\{z_d>g_n(z')\}$ for a function $g_n$ satisfying
\[
 g_n(0)=0,\qquad \nabla g_n(0)=0,\qquad
 \norm{g_n}_{C^{2,\gamma}(B'_r)}\le C.
\]
Centered at $p_n$ in the rotated coordinates, $\partial D_n$ is therefore the graph of $G_n(y'):=\kappa_n g_n(y'/\kappa_n)$ on $B'_{\kappa_n r}$. For any fixed $R>0$ and all $n$ large enough that $\kappa_n r>R$, Taylor's theorem and the uniform $C^{2,\gamma}$ bound on $g_n$ yield
\[
 \sup_{B'_R}|G_n|\le \frac{CR^2}{\kappa_n},\qquad
 \sup_{B'_R}|\nabla G_n|\le \frac{CR}{\kappa_n},\qquad
 \sup_{B'_R}|D^2G_n|\le \frac{C}{\kappa_n},
\]
and
\[
 [D^2G_n]_{C^{0,\gamma}(B'_R)}
 \le \frac{C}{\kappa_n^{1+\gamma}}.
\]
Since the dilated coordinate cylinders have scale $\kappa_n r\to\infty$, they eventually contain every fixed neighborhood of $p_n$, and no other component of $\partial D_n$ enters that neighborhood because $g_n$ describes the full boundary in the unscaled cylinder.

Moreover, since $x_n\in D_n$ is an interior point and $p_n\in\partial D_n$ minimizes the distance from $x_n$ to $\partial D_n$, the open ball $B_{\ell_n}(x_n)\subset D_n$ is internally tangent to $\partial D_n$ at $p_n$. Hence $x_n-p_n$ points along the inward unit normal at $p_n$, which gives $O_n(x_n-p_n)=\ell_n e_d$. Shifting the origin further to $x_n$ shifts the boundary graph to $G_n(y')-\ell_n$, which converges in $C^{2,\beta}(B'_R)$ to the constant $-\ell$ for every $0<\beta<\gamma$. Thus $E_n\to H_\ell$ locally, and $\ell_n\ge\delta$ immediately yields $\ell\ge\delta$ and $0\in H_\ell$.
\end{proof}

\begin{lemma}
\label{lem:dilated-obstruction}
Suppose $\kappa_n\to\infty$ and $D_n=\kappa_n\Omega$. For each $n$, let $\alpha_n\in(0,1)$ and
\[
 q_n\in C^{0,\alpha_n}_{\mathrm{loc}}(\overline{D_n};\R^d)
       \cap L^\infty(D_n;\R^d),
 \qquad \norm{q_n}_{L^\infty(D_n)}\longrightarrow0.
\]
Let $s_n,r_n\in\bigcup_{0<\alpha<1}\mathcal D_\alpha(D_n)$ have supremum norms tending to zero. Let $u_n$ and $v_n$ be positive bounded solutions on $D_n$ for $s_n,r_n$, respectively, allowing $u_n=v_n$, and set
\[
 c_n(x)=-\int_0^1
 f'\bigl(v_n(x)+t(u_n(x)-v_n(x))\bigr)\,dt.
\]
Then there is no sequence of bounded classical functions $h_n$ in $C^2(D_n)\cap C(\overline{D_n})$ satisfying
\begin{equation}\label{eq:dilated-normalized}
 \begin{cases}
 (-\Delta+q_n\cdot\nabla+c_n)h_n=g_n&\text{in }D_n,\\
 h_n=0&\text{on }\partial D_n,
 \end{cases}
 \qquad \norm{h_n}_{L^\infty(D_n)}=1,\quad \norm{g_n}_\infty\to0.
\end{equation}
\end{lemma}

\begin{proof}
Assume to the contrary that such a sequence $(h_n)$ exists. Lemma~\ref{lem:ball-subsolution} gives $0<u_n,v_n\le1$ in $D_n$, so $|c_n|\le M:=\norm{f'}_{L^\infty([0,1])}$. Passing to sufficiently large $n$ so that $\kappa_n\ge1$, the domains $D_n$ share common uniform $C^{2,\gamma}$ geometric parameters. Since $h_n,q_n,c_n,g_n$ are uniformly bounded, \eqref{eq:uniform-gradient-estimate} of Lemma~\ref{lem:local-estimates} yields $\norm{\nabla h_n}_{L^\infty(D_n)}\le C$ for a constant $C>0$ independent of $n$.

Pick points $x_n\in D_n$ with $|h_n(x_n)|\ge1/2$. When $\partial D_n\ne\varnothing$, let $p_n\in\partial D_n$ be a nearest boundary point to $x_n$, so that $(p_n,x_n]\subset D_n$. Since $h_n\in C(\overline{D_n})$ and $h_n(p_n)=0$, the mean-value theorem along this segment gives $1/2\le|h_n(x_n)|\le C|x_n-p_n|$, and hence
\begin{equation}\label{eq:dilated-point-distance}
 \dist(x_n,\partial D_n)\ge\delta:=\frac{1}{2C}>0,
\end{equation}
with the convention $\dist(x_n,\varnothing)=+\infty$ if $D_n=\R^d$.

By Lemma~\ref{lem:dilated-limits}, after passing to a subsequence we find orthogonal matrices $O_n$ such that the domains $E_n:=T_n(D_n)$, where $T_n(x)=O_n(x-x_n)$, converge locally to a limit domain $E$ which is either $\R^d$ or a half-space $H_\ell$ with $\ell\ge\delta$. Writing $\widetilde z_n=z_n\circ T_n^{-1}$ for scalar functions on $D_n$ and $\widetilde q_n(y)=O_n q_n(T_n^{-1}y)$, the equations keep the same form on $E_n$, $\norm{\widetilde q_n}_{L^\infty(E_n)}=\norm{q_n}_{L^\infty(D_n)}\to0$, and $|\widetilde h_n(0)|=|h_n(x_n)|\ge1/2$. The same transformation of $s_n,r_n$ preserves their supremum norms, and the transformed residual is $g_n\circ T_n^{-1}$ with supremum norm tending to zero. In view of \eqref{eq:dilated-point-distance}, we have $B_\delta(0)\subset E_n$ for all $n$ and $0\in E$.

In either case, $E$ is connected and contains balls of arbitrarily large radius. As noted in Section~\ref{sec:compactness}, the zero-drift problem on $E$ has a unique positive bounded Dirichlet solution $U$ (with $U\equiv1$ when $E=\R^d$). By Lemma~\ref{lem:pointed-compactness}, along a further subsequence $\widetilde u_n$ and $\widetilde v_n$ both converge locally to $U$, and $\widetilde h_n$ converges locally to a bounded classical solution $H$ of
\[
 (-\Delta-f'(U))H=0\quad\text{in }E,
 \qquad H=0\quad\text{on }\partial E,
 \qquad |H(0)|\ge\frac12
\]
(omitting the boundary condition when $E=\R^d$). On $\R^d$, \eqref{eq:gap} holds with $V\equiv-f'(1)$ and $\mu=-f'(1)>0$; on a half-space, the positive Dirichlet spectral gap follows from \eqref{eq:model-gap} in Section~\ref{sec:compactness} after an isometry. Lemma~\ref{lem:bounded-kernel} then gives $H\equiv0$, contradicting $|H(0)|\ge1/2$.
\end{proof}

For the coercivity result, we also need a uniform zero-drift spectral gap for the actual solution on the entire dilated domain. For sufficiently large $\kappa$, let $u_{0,\kappa}$ denote its unique zero-drift positive bounded solution from Theorem~A(ii). If $\Omega=\R^d$, then $u_{0,\kappa}\equiv1$ and the gap is $-f'(1)>0$. For the remaining case $\partial\Omega\ne\varnothing$, let $\varphi$ be the one-dimensional positive Dirichlet profile on the half-line and set $\Phi_\kappa(x)=\varphi(\dist(x,\partial(\kappa\Omega)))$. By~\cite[Lemma~3.1 and Proposition~3.4]{BG},
\[
 \norm{u_{0,\kappa}-\Phi_\kappa}_\infty\to0,\qquad
 \lambda(-\Delta-f'(\Phi_\kappa),\kappa\Omega)\to\lambda_*>0,
\]
where $\lambda_*=\lambda(-\partial_y^2-f'(\varphi),\R_+)$ is the positive half-line gap. These results apply to the truncated reaction described in Section~\ref{sec:preliminaries} and thus to the solutions and potentials on $[0,1]$. By the self-adjoint Rayleigh characterization~\cite[Proposition~2.3(vi)]{BR15}, for every $\psi\in H_0^1(\kappa\Omega)$,
\begin{align*}
 \int_{\kappa\Omega}(|\nabla\psi|^2-f'(u_{0,\kappa})\psi^2)\,dx
 &\ge\Bigl(\lambda(-\Delta-f'(\Phi_\kappa),\kappa\Omega)\\
 &\hspace{1.1cm}-\omega_f(\norm{u_{0,\kappa}-\Phi_\kappa}_\infty)\Bigr)\norm\psi_2^2.
\end{align*}
Hence, after increasing the dilation threshold, there is $\mu>0$ depending only on $f$ and $\Omega$ such that
\begin{equation}\label{eq:dilation-gap}
 \int_{\kappa\Omega}(|\nabla\psi|^2-f'(u_{0,\kappa})\psi^2)\,dx
 \ge\mu\norm{\psi}_{L^2(\kappa\Omega)}^2
 \qquad(\psi\in H_0^1(\kappa\Omega)).
\end{equation}

\section{Uniform A Priori Estimates and Coercivity}\label{sec:quantitative}
\begin{proof}[Proof of Theorem~\ref{thm:apriori}]
First consider the supremum estimate. If no constants $\eps,C>0$ with the asserted dependence exist, there are drifts $p_n,r_n,q_n$ with maximum supremum norm less than $1/n$, positive bounded solutions $u_n,v_n$ for $p_n,r_n$, and nonzero bounded classical Dirichlet functions $h_n$ such that
\[
 \norm{h_n}_\infty>n\norm{(P_{q_n}+c_{u_n,v_n})h_n}_\infty .
\]
In the dilation case the failure of a uniform triple $(\kappa_0,\eps,C)$ permits choosing the same data on $D_n=\kappa_n\Omega$ with $\kappa_n\ge n$. Dividing by $\norm{h_n}_\infty$ and writing $c_n=c_{u_n,v_n}$, we obtain normalized equations with $\norm{h_n}_\infty=1$ and residuals $g_n=(P_{q_n}+c_n)h_n$ satisfying $\norm{g_n}_\infty<1/n$.

On an AUL epigraph this is excluded by Lemma~\ref{lem:epigraph-obstruction}, and on large dilations by Lemma~\ref{lem:dilated-obstruction}. In an exterior domain, the convergence result in Section~\ref{sec:exterior} applied to $p_n$ and $r_n$ yields $u_n,v_n\to u_0$ locally in $C^1$ up to the boundary. By Lemma~\ref{lem:bounds} and \eqref{eq:negative}, $|c_n|\le M$ and $c_n\ge\delta$ outside the fixed ball $B_R$ for all sufficiently large $n$, with $M,\delta,R$ as in Section~\ref{sec:exterior}. The secant formula and uniform continuity of $f'$ on $[0,1]$ give $c_n\to-f'(u_0)$ locally uniformly. Thus the normalized equations contradict the obstruction \eqref{eq:diff}. This proves the supremum bound in every setting.

The gradient bound follows from Lemma~\ref{lem:local-estimates} and the uniform bound on $c_{u,v}$ supplied by Lemma~\ref{lem:ball-subsolution}. The geometric parameters are uniform for dilations with $\kappa\ge1$. All constants therefore have the asserted dependence.
\end{proof}

\begin{proof}[Proof of Theorem~\ref{thm:epigraph}]
The epigraph $\Omega$ contains balls of arbitrarily large radius. Indeed, given $r>0$, choose $H$ such that
\[
  H-r>\max_{|x'|\le r}\phi(x').
\]
Then the closed ball centered at $(0,H)$ with radius $r$ lies in $\Omega$.
Lemma~\ref{lem:ball-subsolution} therefore gives existence of a positive bounded solution for sufficiently small $\norm{q}_\infty$ and shows that all positive bounded solutions take values in $(0,1)$.

If $u,v$ are positive bounded solutions for the same sufficiently small drift $q$, their difference satisfies $(P_q+c_{u,v})(u-v)=0$ with zero boundary data. Theorem~\ref{thm:apriori} gives $u=v$. Taking $v=u$ and $p=r=q$ in that theorem excludes all nonzero bounded classical Dirichlet kernel elements of $P_q-f'(u)$.
\end{proof}

\begin{proof}[Proof of Corollary~\ref{cor:flat}]
Asymptotically flat epigraphs are AUL by \cite[Section~4.2]{BG}, so Theorem~\ref{thm:epigraph} applies.
\end{proof}

We next apply the a priori estimate to exterior domains.

\begin{proof}[Proof of Theorem~\ref{thm:main} and Corollary~\ref{cor:nondeg}]
When $\norm{q}_\infty \le Q_\theta$, it follows from Lemma~\ref{lem:bounds} that \eqref{eq:main} has a positive bounded solution.
Here $Q_\theta$ is as in Section~\ref{sec:exterior}. The uniqueness and nondegeneracy follow by the same application of Theorem~\ref{thm:apriori} as in the AUL case.
\end{proof}

For large dilations, it remains to ensure existence uniformly in the dilation parameter.

\begin{proof}[Proof of Theorem~\ref{thm:dilations}]
Let $r_{1/2},Q_{1/2}>0$ be the constants in Lemma~\ref{lem:ball-subsolution} for $\theta=1/2$, and pick a closed ball $\overline{B_\rho(a)}\subset\Omega$ together with $\kappa_E\ge1$ satisfying $\kappa_E\rho>r_{1/2}$. Then $\kappa\Omega$ contains a closed ball of radius $r_{1/2}$ for every $\kappa\ge\kappa_E$, so Lemma~\ref{lem:ball-subsolution} yields at least one positive bounded classical solution whenever $\norm{q}_{L^\infty(\kappa\Omega)}\le Q_{1/2}$ (when $\Omega=\R^d$, $u\equiv1$ is already a solution).

Choose the dilation threshold to be the maximum of $\kappa_E$ and the threshold in Theorem~\ref{thm:apriori}, and take the minimum of the two drift bounds. The same difference and kernel argument proves uniqueness and nondegeneracy, uniformly for all sufficiently large dilations.
\end{proof}

\begin{proof}[Proof of Corollary~\ref{cor:lipschitz}]
Set $h=u_p-u_r$ and $c=c_{u_p,u_r}$. Subtract the equations with both left-hand sides expressed using $P_p$:
\[
 (P_p+c)h=(r-p)\cdot\nabla u_r\quad\text{in }D,\qquad h=0\quad\text{on }\partial D.
\]
Since $0<u_r\le1$, Lemma~\ref{lem:local-estimates} with $g=f(u_r)$ and $c=0$ gives $\norm{\nabla u_r}_\infty\le C_2$ uniformly. Applying Theorem~\ref{thm:apriori} to the displayed equation proves~\eqref{eq:lipschitz}. In the same way~\eqref{eq:uniform-local-estimates} also yields, for each $1<s<\infty$,
\[
 \sup_{x\in\overline D}\norm{u_p-u_r}_{W^{2,s}(D\cap B_{r_*}(x))}
 \le C_s\norm{p-r}_\infty,
\]
with $r_*$ as in Lemma~\ref{lem:local-estimates} and a constant of the corresponding uniform dependence.
\end{proof}

\subsection{Uniform coercivity of the linearized forms}

\begin{proof}[Proof of Theorem~\ref{thm:coercivity}]
Let $u_0$ denote the zero-drift solution on the same domain $D$ as $u_q$ (thus $u_0=u_{0,\kappa}$ for a dilation). By Theorem~\ref{ep:strict-stability}, Lemma~\ref{lem:ext-gap}, and~\eqref{eq:dilation-gap}, respectively, there is a positive constant $\mu$ such that
\begin{equation}\label{eq:base-gap}
 E_0[\psi]:=\int_D(|\nabla\psi|^2-f'(u_0)|\psi|^2)\,dx
 \ge\mu\norm\psi_2^2\qquad(\psi\in H_0^1(D;\mathbb C)).
\end{equation}
Here and below, the real-valued gap extends to complex-valued functions by applying it to the real and imaginary parts. The constant $\mu$ is uniform for sufficiently large dilations. With $M=\norm{f'}_{L^\infty([0,1])}$,
\[
 \norm\psi_2^2\le\mu^{-1}E_0[\psi],\qquad
 \norm{\nabla\psi}_2^2\le(1+M/\mu)E_0[\psi].
\]
Corollary~\ref{cor:lipschitz} gives $\norm{u_q-u_0}_\infty\le C_3 Q$ for $Q=\norm q_\infty$, with $C_3$ uniform in the dilation case. Both solutions take values in $[0,1]$, so $\norm{f'(u_q)-f'(u_0)}_\infty\le\omega_f(C_3Q)$. The drift term is estimated directly by Cauchy--Schwarz, without differentiating $q$:
\begin{align*}
 \operatorname{Re}\mathfrak a_q[\psi]
 &\ge E_0[\psi]-Q\norm{\nabla\psi}_2\norm\psi_2-\omega_f(C_3Q)\norm\psi_2^2\\
 &\ge\left(1-Q\sqrt{\frac{1+M/\mu}{\mu}}-\frac{\omega_f(C_3Q)}{\mu}\right)E_0[\psi].
\end{align*}
Since $\omega_f(t)\to0$ as $t\downarrow0$, decreasing $\eps$ makes the factor at least $1/2$. The preceding gradient and $L^2$ bounds yield
\[
 \operatorname{Re}\mathfrak a_q[\psi]\ge\tfrac12E_0[\psi]
 \ge\frac{1}{2(1+(M+1)/\mu)}\norm\psi_{H^1(D)}^2.
\]
Thus~\eqref{eq:coercivity} holds, with constants independent of all drift H\"older seminorms and independent of $\kappa$ above the threshold. The drift term is estimated without integration by parts, so neither its divergence nor its boundary normal component is required to be small or to vanish.
\end{proof}

\noindent\textbf{Acknowledgments.}
M. Liu is supported by NSFC (No.~12601191).
W. Zou is supported by the National Key R\&D Program of China
(Grant No.~2023YFA1010001) and NSFC (No.~12171265).

\vskip0.2in
\noindent\textbf{AI use declaration.}
Motivated by the open questions raised by Berestycki and Graham (\emph{Arch. Ration. Mech. Anal.}, 2026), we proposed the following ideas: (1) reduce the small-drift problem to zero-drift nondegeneracy via compactness; (2) use stability at infinity to establish a global spectral gap on AUL epigraphs. Then we used ChatGPT to explore possible proof strategies. ChatGPT was also used to develop the quantitative a priori and coercivity arguments and to improve the language and presentation of the manuscript. The authors assume full responsibility for the mathematical validity, accuracy, and integrity of the proofs.


\begin{thebibliography}{99}
\small
\bibitem{Amann}
H. Amann,
Fixed point equations and nonlinear eigenvalue problems in ordered Banach
spaces, \emph{SIAM Rev.} \textbf{18} (1976), 620--709.
Erratum, \emph{SIAM Rev.} \textbf{19} (1977), vii.

\bibitem{BCN96}
H. Berestycki, L. A. Caffarelli and L. Nirenberg,
Inequalities for second-order elliptic equations with applications to
unbounded domains. I,
\emph{Duke Math. J.} \textbf{81} (1996), 467--494.

\bibitem{BCN}
H. Berestycki, L. A. Caffarelli and L. Nirenberg,
Monotonicity for elliptic equations in unbounded Lipschitz domains,
\emph{Comm. Pure Appl. Math.} \textbf{50} (1997), 1089--1111.

\bibitem{BCN97}
H. Berestycki, L. A. Caffarelli and L. Nirenberg,
Further qualitative properties for elliptic equations in unbounded domains,
\emph{Ann. Scuola Norm. Sup. Pisa Cl. Sci.} (4) \textbf{25} (1997), 69--94.

\bibitem{BG22}
H. Berestycki and C. Graham,
Reaction--diffusion equations in the half-space,
\emph{Ann. Inst. H. Poincar\'e C Anal. Non Lin\'eaire}
\textbf{39} (2022), 1053--1095.

\bibitem{BGKPP}
H. Berestycki and C. Graham,
The steady states of strong-KPP reactions in general domains,
\emph{J. Eur. Math. Soc.} (2025), published online first.

\bibitem{BG}
H. Berestycki and C. Graham,
A stable-compact method for qualitative properties of semilinear elliptic
equations, \emph{Arch. Ration. Mech. Anal.} \textbf{250} (2026), Article~21.

\bibitem{BGW}
H. Berestycki, C. Graham and J. Wei,
Uniqueness and multiplicity for semilinear elliptic problems in unbounded domains,
\emph{Ann. PDE} \textbf{12} (2026), Article~36.

\bibitem{BHR}
H. Berestycki, F. Hamel and L. Rossi,
Liouville-type results for semilinear elliptic equations in unbounded domains,
\emph{Ann. Mat. Pura Appl.} (4) \textbf{186} (2007), 469--507.

\bibitem{BL80}
H. Berestycki and P.-L. Lions,
Some applications of the method of super and subsolutions,
in: \emph{Bifurcation and Nonlinear Eigenvalue Problems},
Lecture Notes in Mathematics, vol.~782, Springer, Berlin, 1980, pp.~16--41.

\bibitem{BN91}
H. Berestycki and L. Nirenberg,
On the method of moving planes and the sliding method,
\emph{Bol. Soc. Brasil. Mat. (N.S.)} \textbf{22} (1991), 1--37.

\bibitem{BNV94}
H. Berestycki, L. Nirenberg and S. R. S. Varadhan,
The principal eigenvalue and maximum principle for second-order elliptic
operators in general domains,
\emph{Comm. Pure Appl. Math.} \textbf{47} (1994), 47--92.

\bibitem{BR06}
H. Berestycki and L. Rossi,
On the principal eigenvalue of elliptic operators in $\mathbb R^N$ and applications,
\emph{J. Eur. Math. Soc.} \textbf{8} (2006), 195--215.

\bibitem{BR15}
H. Berestycki and L. Rossi,
Generalizations and properties of the principal eigenvalue of elliptic
operators in unbounded domains,
\emph{Comm. Pure Appl. Math.} \textbf{68} (2015), 1014--1065.

\bibitem{BO}
H. Brezis and L. Oswald,
Remarks on sublinear elliptic equations,
\emph{Nonlinear Anal.} \textbf{10} (1986), 55--64.

\bibitem{GNN79}
B. Gidas, W.-M. Ni and L. Nirenberg,
Symmetry and related properties via the maximum principle,
\emph{Comm. Math. Phys.} \textbf{68} (1979), 209--243.

\bibitem{GT}
D. Gilbarg and N. S. Trudinger,
\emph{Elliptic Partial Differential Equations of Second Order},
second edition, Classics in Mathematics, Springer-Verlag, Berlin, 2001.

\bibitem{JiEpigraphs}
W. Ji and C. Wang,
Uniqueness and nonuniqueness of positive bounded solutions for semilinear
Dirichlet problems in epigraphs,
preprint, \href{https://arxiv.org/abs/2611.40641v2}{arXiv:2611.40641v2}, 2026.

\bibitem{JiShuai}
W. Ji and W. Shuai,
Nonuniqueness for monostable elliptic equations in the complement of two balls,
preprint, \href{https://arxiv.org/abs/2612.18416v1}{arXiv:2612.18416v1}, 2026.

\bibitem{JW}
W. Ji and S. Wu,
Uniqueness and nondegeneracy of positive bounded solutions for semilinear
Dirichlet problems in exterior-star domains,
preprint, \href{https://arxiv.org/abs/2611.19314v2}{arXiv:2611.19314v2}, 2026.

\bibitem{Nordmann}
S. Nordmann,
Maximum principle and principal eigenvalue in unbounded domains under general boundary conditions,
preprint, \href{https://arxiv.org/abs/2102.07558v1}{arXiv:2102.07558v1}, 2021.

\bibitem{PT}
Y. Pinchover and K. Tintarev,
A ground state alternative for singular Schr\"odinger operators,
\emph{J. Funct. Anal.} \textbf{230} (2006), 65--77.

\bibitem{PW}
M. H. Protter and H. F. Weinberger,
\emph{Maximum Principles in Differential Equations},
Springer-Verlag, New York, 1984.

\bibitem{RT}
L. Rossi and O. Tough,
Sharp dimension threshold for unique FKPP steady states and BBM recurrence,
preprint, \href{https://arxiv.org/abs/2610.17121v1}{arXiv:2610.17121v1}, 2026.

\bibitem{SZ}
S. Sun and X. Zhang,
Parameter-uniform Robin uniqueness on large dilations,
preprint, \href{https://arxiv.org/abs/2608.30211v3}{arXiv:2608.30211v3}, 2026.
\end{thebibliography}
\end{document}